\documentclass[11pt,reqno,a4wide]{article}
\usepackage{a4wide}
\usepackage{eurosym}
\usepackage{comment}
\usepackage{mathptmx}
\usepackage{amssymb}
\usepackage{amsfonts}
\usepackage{amsthm}
\usepackage{amsmath}
\usepackage{graphicx}
\usepackage{caption}
\usepackage{shadow}
\usepackage[all]{xy}
\usepackage{enumerate}
\usepackage{makeidx}
\usepackage{mathrsfs}
\usepackage{upgreek}
\usepackage{stmaryrd}
\usepackage[utf8]{inputenc}
\usepackage{array}
\usepackage{tikz-cd}
\usepackage{thumbpdf}
\usepackage[pagebackref]{hyperref}
\usepackage{textcomp}
\usepackage{chapterbib}
\usepackage{graphics}
\usepackage{longtable}
\usepackage{bm}
\usepackage{adjustbox}
\usepackage{centernot}
\usepackage{setspace}
\usepackage{imakeidx}
\usepackage{tikz}
\usepackage{tikz-cd}
\usepackage{float}

\usetikzlibrary{positioning}
\makeindex
\newtheorem{theorem}{Theorem}[section]
\newtheorem{lem}[theorem]{Lemma}
\newtheorem{thm}[theorem]{Theorem}
\newtheorem{prop}[theorem]{Proposition}
\newtheorem{cor}[theorem]{Corollary}
\theoremstyle{definition}
\newtheorem*{Beweis}{Proof}

\newtheorem{defn}[theorem]{Definition}

\newtheorem{rem}[theorem]{Remark}
\newtheorem{rems}[theorem]{Remarks}
\newtheorem{punto}[theorem]{}
\theoremstyle{remark}

\newtheorem{ex}[theorem]{Example}
\newtheorem{exs}[theorem]{Examples}
\input{tcilatex}
\begin{document}

\title{{Semirings with Modular Lattices of (Subtractive) Ideals}\thanks{%
\textbf{Keywords:} Semiring; Hemiring; Demiring; Subtractive Ideal ($k$-Ideal); Modular Lattice; Distributive Lattice; Kuratowski Semiring; Nucleus Semiring} }
\author{Jawad Abuhlail \\
\text{abuhlail@kfupm.edu.sa; abuhlail@yahoo.de}\\
Department of Mathematics\\
Center for Intelligent Secure Systems\\
King Fahd University of Petroleum $\&$ Minerals\\
31261 Dhahran, KSA}
\date{\today}
\maketitle

\begin{abstract}
The lattices $\mathfrak{I}(S)$ ($\mathfrak{K}(S)$)\ of (subtractive) ideals
of any semiring is complete but not necessarily modular even for commutative
additively idempotent semirings. We call a semiring $S$ \emph{bi-modular} ($%
k $\emph{-bi-modular}) iff $\mathfrak{I}(S)$ ($\mathfrak{K}(S)$) is modular.
We investigate two main classes of $k$-bi-modular semirings, namely the
\emph{bi-Kuratowski semirings} and the \emph{bi-nucleus semirings} whose
intersection contains \emph{properly} the class of bi-subtractive semirings.
We provide several characterizations of these semirings and illustrate our
results with numerous examples and counterexamples. Moreover, we provide
one-sided versions of our main results for non-commutative semirings using
(subtractive) left/right ideals and provide counterexamples showing that
these notions are \emph{not} left/right symmetric and that some results for
some \emph{bi-notions} fail to have one-sided versions.
\end{abstract}

\section*{Introduction}

\bigskip

A semiring is (roughly)\ an associative ring \emph{not necessarily} with
subtraction. To reduce the big gap between weird Ideal Theory of Semirings
and the nice Ideal Theory of Rings, M. Henriksen \cite{Hen1958} introduced
the most important class of ideals of semirings: the \emph{subtractive ideals%
} (also called $k$\emph{-ideals}). However, he made a wrong claim (with no
proof), namely\ that the class $\mathfrak{K}(S)$ of $k$-ideals of \emph{any}
hemiring is modular. Unfortunately, this claim was repeated in several
recent manuscripts (e.g. \cite{GD2024}, \cite{SGBS}, \cite{Gos2023}). In
\cite{Abu2026}, we built a machinery that uses \emph{semirings induced by
semilattices} to provide families of commutative additively idempotent
semirings $S$ for which $\mathfrak{K}(S)$ is \emph{nonmodular}. In this
manuscript, we study semirings whose classes of all (subtractive)\ ideals is
a modular lattice and call them \emph{modular} ($k$\emph{-modular}) \emph{%
semirings}. Moreover, we present and investigate left/right versions of
these notions for noncommutative semirings using the (subtractive)\
left/right ideals.

\bigskip

There is \emph{no} unified definition of a semiring in the literature. To
avoid any possible confusion, we give the main types of \emph{semirings} in
the literature different names. We follow \cite{Abu2026} in calling the most
general version for which the existence of neutral elements is \emph{not}
assumed a \emph{demiring,} and follow Golan \cite{Gol1999} in calling a
demiring with an absorbing additively neutral element $0$ a \emph{hemiring},
and a hemiring with a multiplicative neutral element $1\neq 0$ a \emph{%
semiring}. We tried our best to follow the optimal plan:\ when providing a
positive result we try to prove it in the most general possible class
(beginning with \emph{demirings}), and when providing a negative result we
try to disprove it, mainly with a counterexample, in the most restrictive
possible class (beginning with \emph{semirings}).

\bigskip

In Section 1, we present the main definitions from Lattice Theory and Theory
of Semirings. We make the convention that the underlying set of any
(semi)lattice, demiring, (pre-)hemiring, or semiring \emph{we start with}
has at least two-elements (this \emph{does} not apply to substructures like
up-sets, down-sets, order ideals, ideals).

\bigskip

While the intersection of any two ideals of a demiring is non-empty, there
are demirings for which the intersection of an \emph{infinite} collection of
ideals is empty (see Example \ref{Zmax-min}). Much worse: there are
demirings with left (right) ideals $I,$ $J$ such that $I\cap J=\varnothing $
(Example \ref{comp-L-not-R}). The reason for this phenomena is the lack of
absorbing (resp. left absorbing, right absorbing) $0$ in demirings that are
\emph{not} hemiring (resp. left hemiring, right hemirings). That very reason
makes it also possible to \emph{loose }the standard convention in hemirings
(resp. left hemirings, right hemirings), namely:%
\begin{equation}
I+_{\text{set}}J:=\{a+b\mid a\in I,\text{ }b\in J\}=I+J  \label{I+set J=I+J}
\end{equation}%
for any pair $\{I,J\}\ $of two-sided (resp. left, right)\ ideals.

\bigskip

In Section 2, we introduce and investigate the classes of bi-join (resp.
left-join, right-join) demirings for which (\ref{I+set J=I+J}) holds for all
two-sided (resp. left, right)\ ideals. We introduce and investigate also the
classes of \emph{left-meet} (\emph{right-meet})\ demirings as ones for which
the intersection of any two left (resp. right)\ ideals is \emph{nonempty},
as well as the classes of \emph{completely bi-meet} (resp. \emph{completely
left-meet}, \emph{completely right-meet})\ demirings as ones for which the
intersection of any collection of two-sided (resp. left, right)\ ideals is
nonempty. The one-sided versions of the these notions are \emph{not}
symmetric. For instance Example \ref{comp-L-not-R} shows that $\mathbb{W}%
_{\max }^{\cdot _{l}}$ is completely left-meet and left-join, but \emph{%
neither} right-meet \emph{nor} right-join.

\bigskip

In Section 3, we study the \emph{subtractive closure} of a subset of a
demiring $S$ and clarify the difference between different potential closures
that appeared in the literature and caused confusion about the lattice of
subtractive subsets and ideals (as shown in Example \ref{W-different}). We
also provide several technical lemmata that will be used in the sequel (e.g.
Lemma \ref{sub-equiv}, Lemma \ref{arbit-sum}).

\bigskip

In Section 4, we study modular demirings $S$ (for which the class $(%
\mathfrak{I}(S),+)$ is a modular join-semilattice). Let $(L,\vee )$ be a
join-semilattice and fix $c\in L.$ In Theorem \ref{id-modular}, we prove
that the induced commutative additively idempotent demiring $D_{\vee
}^{c}(L) $ is modular if and only if $U_{c}:=[c\uparrow )$ is a chain and $c$
is a \emph{lower bound} of the join $a\vee b$ of any pair $\{a,b\}$ of
incomparable elements of $L.$ If $(L,\vee ,0)$ is a bounded join-semilattice
(with join-irreducible top $1\neq 0$), then Corollary \ref{L-mod} concludes
that the hemiring $H_{\vee }(L):=D_{\vee }^{0}(L)$ is modular if and only if
$L$ is a chain. Example \ref{boolean-UT} shows that the eight-element
semiring $U_{2}(\mathbb{B})$ of upper triangular $2\times 2$ matrices over
the Boolean semiring $\mathbb{B}$ is bi-modular but \emph{neither} left
modular \emph{nor} right modular.

\bigskip

In Section 5, and inspired by \cite{Nas}, we study two main classes of
demirings: the \emph{bi-Kuratowski semirings }(for which the subtractive
closure and the addition of any pair of ideals commute) and the \emph{%
bi-nucleus semirings} (for which the subtractive closure and the
intersection of any pair of ideals commute). Every bi-subtractive demiring
is both bi-Kuratowski and bi-nucleus, but the converse is not true: The
commutative semiring $B(3,2)$ in \ref{B(3,2)} is Kuratowski and nucleus but
\emph{not} subtractive. Proposition \ref{leftN-leftM} shows that, for any
left (right) nucleus demiring $S,$ we have $I\cap J\neq \varnothing $ for
any pair $\{I,J\}\ $of left (right) ideals of $S.$

\bigskip

Theorem \ref{kurat-equiv} provides several characterizations of
bi-Kuratowski demirings; in particular, it shows that a demiring $S$ is a
bi-Kuratowski if and only if the addition of any two ($k$-finitely
generated) subtractive ideals of $S$ is subtractive. These characterizations
suggest introducing the wider class of \emph{weakly bi-Kuratowski demirings}%
; Example \ref{wK-not-K} shows that this new class contains the class of
bi-Kuratowski demirings \emph{properly} but it is too big to be a subclass
of the class of $k$-bi-modular demirings.

\bigskip

Theorem \ref{nucleus-equiv} characterizes the bi-nucleus demirings by
restricting the defining criteria to finitely generated ideals. In
Proposition \ref{ex-bi-Kurat} we show that $k$-bi-uniserial demiring are
bi-Kuratowski demirings and that bi-uniserial demiring are bi-nucleus
demirings. Example \ref{k-uniserial} shows that, even for a commutative
additively idempotent semiring $S,$ the sufficient condition that $S$ is
uniserial cannot be weakened to $S$ is $k$-uniserial to guarantee that $S$
is a nucleus semiring. We provide counterexamples to illustrate that the
notions we introduce are \emph{not} symmetric, and examples (for instance
Example \ref{1-sided-wrong}) to show that some two-sided results fail to
have a one-sided version.

\newpage

\section{Preliminaries}

In this section, we present the main definitions from the Lattice Theory
(following Gr\"{a}zer \cite{Gra2010}) and Theory of Semirings (following
Golan \cite{Gol1999}).

\bigskip

\begin{punto}
A \emph{join-semilattice} $(L,\vee )\ $is said to be a

\textbf{bounded semilattice }iff there is $0\in L$ such that $0\leq x$ for
all $x\in L;$

\textbf{complete join-semilattice }iff $\bigvee\limits_{x\in A}x\in L$ for
\emph{any} (possibly empty or infinite) subset $A\subseteq L;$

\textbf{modular join-semilattice} iff for all $u,v,w\in L$ with $u\leq w\leq
u\vee v$ there exists $y\in L$ with $y\leq v$ such that $w=u\vee y.$

\textbf{distributive join-semilattice} iff for all $u,v,w\in L$ with $u\leq
v\vee w,$ there exist $y,z\in L$ with $y\leq v$ and $z\leq w$ such that $%
u=y\vee z.$

A \emph{meet-semilattice} $(M,\wedge )\ $is said to be bounded (resp.
complete, modular, distributive) iff its dual join-semilattice $(M^{\mathrm{%
op}},\wedge ^{\mathrm{op}})\ $is so.

A lattice $(L,\wedge ,\vee )$ is said to be a \textbf{bounded lattice}
(resp. \textbf{complete lattice}, \textbf{modular lattice}, \textbf{%
distributive lattice})\ iff both the join-semilattice $(L,\vee )$ and the
meet-semilattice $(L,\wedge )\ $are so.
\end{punto}

\bigskip

\begin{punto}
\label{mod-lat-sem}(cf. \cite[Corollary 1.2]{Cor1974}) Let $(L,\wedge ,\vee
).$ It's well-known that $L$ is a modular lattice if and only if $(L,\vee )\
$is a modular join-semilattice if and only if $(L,\wedge )\ $is a modular
meet-semilattice if and only if for any $A,B,C\in L$ with $A\leq C,$ we have%
\begin{equation}
(A\vee B)\wedge C=A\vee (B\wedge C).  \label{mod-lattice}
\end{equation}%
On the other hand, $L$ is a distributive lattice if and only if $(L,\vee )\ $%
is a distributive join-semilattice if and only if $(L,\wedge )\ $is a
distributive meet-semilattice if and only if for any $A,B,C\in L,$ we have%
\begin{equation}
(A\vee B)\wedge C=(A\wedge C)\vee (B\wedge C).  \label{dist-lattice}
\end{equation}
\end{punto}

\begin{punto}
In both diagrams below, the underlying set is $\{e,a,b,c,t\},$ where $e$ is
the bottom and $t$ is the top.
\begin{figure}[th]
\centering
\begin{minipage}{0.47\textwidth}
\centering
\begin{tikzpicture}[scale=1.0, every node/.style={circle,draw,fill=white,inner sep=1.5pt,minimum size=7mm}]
  \node (e) at (0,0) {$e$};
  \node (a) at (-1.15,1) {$a$};
  \node (c) at (-1.15,2) {$c$};
  \node (t) at (0,3) {$t$};
  \node (b) at (1.15,1.5) {$b$};
  \draw (e)--(a)--(c)--(t);
  \draw (e)--(b)--(t);
\end{tikzpicture}
\label{pentagon}
\caption{The \textbf{pentagon} lattice $N_5$.}
\end{minipage}
\hfill
\begin{minipage}{0.47\textwidth}
\centering
\begin{tikzpicture}[scale=1.0, every node/.style={circle,draw,fill=white,inner sep=1.5pt,minimum size=7mm}]
  \node (e) at (0,0) {$e$};
  \node (a) at (-1.15,1.35) {$a$};
  \node (b) at (0,1.65) {$b$};
  \node (c) at (1.15,1.35) {$c$};
  \node (t) at (0,3) {$t$};
  \draw (e)--(a);
  \draw (e)--(b);
  \draw (e)--(c);
  \draw (a)--(t);
  \draw (b)--(t);
  \draw (c)--(t);
\end{tikzpicture}
\label{diamond}
\caption{The \textbf{diamond} lattice $M_3$.}
\end{minipage}
\label{pent-diamond}
\end{figure}
The covering relations are
\begin{eqnarray*}
N_{5} &:&e\prec a\prec c\prec t;\qquad e\prec b\prec t;\qquad b\parallel a,c;
\\
M_{3} &:&e\prec a,b,c;\qquad a,b,c\prec t;\qquad a\parallel b\parallel c.
\end{eqnarray*}
\end{punto}

\begin{lem}
\label{mod-dist}Let $L$ be \emph{any} lattice.

\begin{enumerate}
\item $L$ is modular if and only if $L$ contains \emph{no sublattice}
isomorphic to $N_{5}.$

\item $L$ is distributive if and only if $L$ contains \emph{no sublattice}
isomorphic to $N_{5}$ or $M_{3}.$
\end{enumerate}
\end{lem}

\begin{punto}
A \textbf{demiring} is a datum $S=(S,+,\cdot ),$ where $(S,+)$ is a
commutative semigroup, $(S,\cdot )\ $is a semigroup and the multiplication
distributes over the addition from either side. A \textbf{pre-hemiring} is a
demiring in which $(S,+,0)$ is a monoid with neutral element $0.$ A \textbf{%
left hemiring} (\textbf{right hemiring}) is a pre-hemiring in which the
additive neutral element $0$ is \emph{left absorbing} (\emph{right absorbing}%
)\ in the sense that $0=0\cdot s$ (resp. $s\cdot 0=0$) for all $s\in S.$ A
\textbf{hemiring} is a pre-hemiring which is a left hemiring and a right
hemiring, i.e. a pre-hemiring in which $0$ is absorbing in the sense that $%
s\cdot 0=0=0\cdot s$ for all $s\in S$. A \textbf{semiring} is a hemiring in
which $(S,\cdot ,1)$ is a monoid. A demiring (resp. pre-hemiring, left
hemiring, right hemiring, hemiring, semiring)\ $S$ is said to be \textbf{%
commutative} iff the semigroup $(S,\cdot )$ is commutative.
\end{punto}

\begin{punto}
Let $(S,+,\cdot )\ $be a demiring. A two-sided (resp. left, right) ideals of
$S$ is a \emph{nonempty} subset $I\subseteq S$ such that $I+I\subseteq I$
and $SI\subseteq I$ and $IS\subseteq I$ (resp. $SI\subseteq I,$ $IS\subseteq
I).$ With an ideal of $S$, we mean a two-sided ideal. With $\mathfrak{I}(S)$
(resp. $\mathfrak{I}_{l}(S),$ $\mathfrak{I}_{r}(S)$), we denote the class of
two-sided (resp. left, right)\ ideals of $S.$
\end{punto}

All (semi)rings for us are unital unless otherwise explicitly mentioned. If $%
R$ is a \emph{nonunital} ring, then a two-sided (resp. left, right)\ ideal
of the \emph{hemiring} $R$ is not necessarily a two-sided (resp. left,
right) ideal of the \emph{nonunital} ring $R$ as the following example shows:

\begin{ex}
Consider any Abelian group $(G,+,0)$ as a commutative hemiring with $x\cdot
_{0}y=0$ for all $x,y\in G.$ The class $\mathfrak{I}(H)$ of the \emph{%
hemiring-ideals} of $H=(G;+,0;\cdot _{0})$ is the class of all additive
\emph{submonoids} of $(G,+,0),$ while the class $Ideal(H)\subseteq \mathfrak{%
I}(H)$ of the \emph{ring-ideals }consists only of the additive \emph{%
subgroups} of $(G,+,0).$ This inclusion is usually proper, for example for
the additive group of integers $(\mathbb{Z},+,0).$
\end{ex}

\section{(Completely) Meet Demirings and Join Demirings}

\bigskip

The lack of an absorbing $0$ in a demiring $S$ results in very weird Ideal
Theory. For example, the \emph{set theoretic} sum $I+_{\text{set}}J$ of two
ideals $I,$ $J$ of $S$ might be a proper subset of their \emph{ideal sum} $%
I+J.$ Moreover, an \emph{infinite }(resp. \emph{finite}) intersection of its
two-sided (resp. left, right) ideals might be empty.

\bigskip

\begin{punto}
\label{not-join}Let $(S,+,\cdot )\ $be a demiring. For any nonempty subset $%
A,B\subseteq S,$ we define%
\begin{equation*}
A+_{\text{Set}}B:=\{a+b\text{ }\mid \text{ }a\in A,\text{ }b\in B\}.
\end{equation*}%
If $I,J$ are two-sided (resp. left, right)\ ideals of $S,$ then $I+_{\text{%
Set}}J$ is a two-sided (resp. left, right) ideal; however, $I+_{\text{set}%
}J\subseteq I+J$ and this inclusion \emph{might be strict} as $I+_{\text{set}%
}J$ might not include $I$ or $J,$ while $I+J$ is \emph{smallest} ideal that
contains $I$ and $J$ and is given by%
\begin{equation*}
I+J:=(I\cup J)\cup (I+_{\text{set}}J).
\end{equation*}%
This natural definition of the addition is also consistent with the sum of
an arbitrary \emph{nonempty} collection $\{I_{\lambda }\}_{\Lambda }$ of
two-sided (resp. left, right)\ ideals of $S$ given by%
\begin{equation}
\sum\limits_{\lambda \in \Lambda }I_{\lambda }:=\bigcup\limits_{\varnothing
\neq F\underset{\text{finite}}{\subseteq }\Lambda }\left\{
\sum\limits_{\lambda \in F}a_{\lambda }\mid a_{\lambda }\in I_{\lambda
}\right\} .  \label{sums}
\end{equation}%
Notice that the singleton subfamily $F=\{\lambda \}$ gives $I_{\lambda }$
itself, and so $\bigcup\limits_{\lambda \in \Lambda }I_{\lambda }\subseteq
\sum\limits_{\lambda \in \Lambda }I_{\lambda }.\blacksquare $
\end{punto}

\begin{defn}
We call a demiring $(S,+,\cdot )$ a

\textbf{bi-join} (resp. \textbf{left-join}, \textbf{right-join})\ \textbf{%
demiring} iff $I+_{\text{set}}J=I+J$ for any pair $\{I,J\}$ of two-sided
(resp. left, right)\ ideals of $S;$

$k$-\textbf{bi-join} (resp. $k$-\textbf{left}-\textbf{join}, $k$-\textbf{%
right}-\textbf{join})\ \textbf{demiring} iff $I+_{\text{set}}J=I+J$ for any
pair $\{I,J\}$ of two-sided (resp. left, right)\ $k$-ideals of $S;$

\textbf{join}\ ($k$\textbf{-join}) \textbf{demiring} iff $S$ is a left-join
and right-join ($k$-left-join and $k$-right-join) demiring;

\textbf{left-meet} (\textbf{right-meet})\ \textbf{demiring} iff $I\cap J\neq
\varnothing $ for any pair $\{I,J\}\ $of left (right) ideals of $S;$

$k$\textbf{-left-meet} ($k$-\textbf{right-meet})\ \textbf{demiring} iff $%
I\cap J\neq \varnothing $ for any pair $\{I,J\}\ $of left (right) $k$-ideals
of $S;$

\textbf{meet}\ ($k$\textbf{-meet}) \textbf{demiring} iff $S$ is a left-meet
and right-meet ($k$-left-meet and $k$-right-meet) demiring;

\textbf{completely bi-meet} (resp. \textbf{completely left-meet, completely
right-meet})\ \textbf{demiring} iff $\dbigcap\limits_{\lambda \in \Lambda
}I_{\lambda }\neq \varnothing $ for any collection $\{I_{\lambda
}\}_{\Lambda }$ of two-sided (resp. left, right) ideals of $S;$

\textbf{completely }$k$-\textbf{bi-meet} (resp. \textbf{completely }$k$%
\textbf{-left-meet},\textbf{\ completely }$k$-\textbf{right-meet})\ \textbf{%
demiring} iff $\dbigcap\limits_{\lambda \in \Lambda }I_{\lambda }\neq
\varnothing $ for any collection $\{I_{\lambda }\}_{\Lambda }$ of two-sided
(resp. left, right) $k$-ideals of $S;$

\textbf{completely meet}\ (resp. \textbf{completely} $k$\textbf{-meet})\
\textbf{demiring }iff $S$ is a completely left-meet and completely
right-meet (resp. completely $k$-left-meet and completely $k$-right-meet)
demiring.
\end{defn}

\begin{ex}
\label{ex-hemirings}A pre-hemiring $(S;+,0;\cdot )$ is a hemiring (resp.
right hemiring, left hemiring) if and only if $\{0\}$ is a two-sided (resp.
left, right) ideal. If $S$ is hemiring (resp. left hemiring, right
hemiring), then every two-sided (resp. left, right)\ ideal of $S$ contains $%
0,$ whence $S$ is a bi-join (resp. left join, right join)\ demiring and a
completely meet (resp. completely left-meet, completely right-meet) demiring.
\end{ex}

\begin{ex}
Let $S=(\mathbb{N},+;\cdot ,1),$ be the unital demiring of positive
integers. Consider the collection of (subtractive)\ principal ideals $%
J_{n}:=n\mathbb{N}$ for $n\geq 1.$

\begin{enumerate}
\item $J_{2}=2\mathbb{N}$ and $J_{3}=3\mathbb{N}$ are (subtractive)\ ideals
of $\mathbb{N}$. However, the ideal%
\begin{equation*}
I+_{\text{set}}J=2\mathbb{N}+_{\text{set}}3\mathbb{N}=\{2m+3n\mid m,n\in
\mathbb{N}\}
\end{equation*}%
contains \emph{neither} $I$ \emph{nor} $J!.$ So, $\mathbb{N}$ is \emph{not}
a join demiring.

\item We have%
\begin{equation*}
\bigcap\limits_{n\in \mathbb{N}}J_{n}=\bigcap\limits_{n\in \mathbb{N}}n%
\mathbb{N}=\emptyset .
\end{equation*}%
So, $\mathbb{N}$ is \emph{not} a completely meet demiring.$\blacksquare $
\end{enumerate}
\end{ex}

\begin{ex}
Consider the set $\mathbb{W}$ of whole numbers with the usual order. Then $%
\mathbb{W}_{\max }^{\max }=(\mathbb{W};\max ,0;\max ;0)$ is a commutative
pre-hemiring and clearly%
\begin{equation*}
\mathfrak{I}(\mathbb{W}_{\max }^{\max })=\{[k\uparrow )\mid k\geq 0\}.
\end{equation*}%
For any $k,\ell \in \mathbb{W},$ we have%
\begin{equation*}
\lbrack k\uparrow )\cap \lbrack \ell \uparrow )=[\max \{k,\ell \}\uparrow
)\neq \varnothing ;\quad \bigcap_{k\in \mathbb{W}}[k\uparrow )=\varnothing .
\end{equation*}%
So, $\mathbb{W}_{\max }^{\max }$ is a meet demiring which is \emph{not} a
completely meet demiring. Notice that $\mathbb{W}_{\max }^{\max }$ is \emph{%
not} a hemiring since, for example, $1\cdot 0=\max (1,0)=1\neq
0.\blacksquare $
\end{ex}

\begin{ex}
Consider $\mathbb{W}[\infty ]$ ordered by extending the usual order on $%
\mathbb{W}$ by setting $n<\infty $ for every $n\in \mathbb{W}$. Then $%
\mathbb{W}[\infty ]_{\max }^{\max }:=(\mathbb{W}\cup \{\infty \};\max
,0;\max ,0)$ is a pre-hemiring and clearly
\begin{equation*}
\mathfrak{I}(\mathbb{W}[\infty ]_{\max }^{\max })=\{\{\infty \}\}\cup
\{[n\uparrow )\mid n\in \mathbb{W}\},
\end{equation*}%
Since $\bigcap\limits_{n\in \mathbb{W}}[n\uparrow )=\{\infty \}\neq
\varnothing ,$ we conclude that $S$ is a completely meet demiring. Notice
that $\mathbb{W}[\infty ]_{\max }^{\max }$ is not a hemiring since, for
example, $1\cdot 0=1\neq 0.\blacksquare $
\end{ex}

\begin{lem}
\label{phi(L)}Let $(L,\vee )$ be a join-semilattice, and let $\phi
:L\rightarrow L$ preserve binary joins and satisfy $\phi ^{2}=\phi .$ Then $%
S_{\vee }^{\phi }:=(L,\vee ,\cdot _{\phi })$ is a demiring, where%
\begin{equation*}
x\cdot _{\phi }y=\phi (x)\vee y\text{ for all }x,y\in L.
\end{equation*}
\end{lem}

\begin{Beweis}
Since $(L,\vee )$ is a join-semilattice, we have a commutative semigroup $%
(L,\vee ).$ Since $\phi $ preserves joins and is idempotent, we have for all
$x,y,z\in L:$%
\begin{equation*}
\begin{tabular}{lllll}
$(x\cdot _{\phi }y)\cdot _{\phi }z$ & $=$ & $\phi (x\cdot _{\phi }y)\vee z$
& $=$ & $\phi (\phi (x)\vee y)\vee z$ \\
& $=$ & $(\phi ^{2}(x)\vee \phi (y))\vee z$ & $=$ & $(\phi (x)\vee \phi
(y))\vee z$ \\
& $=$ & $\phi (x)\vee (\phi (y)\vee z)$ & $=$ & $\phi (x)\vee (y\cdot _{\phi
}z)$ \\
& $=$ & $x\cdot _{\phi }(y\cdot _{\phi }z),$ &  &
\end{tabular}%
\end{equation*}%
and so $(L,\cdot _{\phi })$ is a semigroup. Moreover, we have for all $%
x,y,z\in L:$%
\begin{equation*}
\begin{tabular}{lllll}
$x\cdot _{\phi }(y\vee z)$ & $=$ & $\phi (x)\vee (y\vee z)$ & $=$ & $(\phi
(x)\vee y)\vee z$ \\
& $=$ & $(\phi (x)\vee y)\vee (\phi (x)\vee z)$ & $=$ & $(x\cdot _{\phi
}y)\vee (x\cdot _{\phi }z)$%
\end{tabular}%
\end{equation*}%
and%
\begin{equation*}
\begin{tabular}{lllll}
$(x\vee y)\cdot _{\phi }z$ & $=$ & $\phi (x\vee y)\vee z$ & $=$ & $(\phi
(x)\vee \phi (y))\vee z$ \\
& $=$ & $(\phi (x)\vee z)\vee (\phi (y)\vee z)$ & $=$ & $(x\cdot _{\phi
}z)\vee (y\cdot _{\phi }z).$%
\end{tabular}%
\end{equation*}%
and so $\cdot _{\phi }$ distributes over $\vee $ from both sides.$%
\blacksquare $
\end{Beweis}

\begin{ex}
\label{left-not-right}Consider $\mathbb{W}[\infty ]:=\mathbb{W}[\infty ]$
with the usual order of $\mathbb{W}$ extended to $\mathbb{W}[\infty ]$ by
declaring $n<\infty $ for all $n\in \mathbb{W}.$ Consider%
\begin{equation*}
\phi :\mathbb{W}[\infty ]\longrightarrow \mathbb{W}[\infty ],\text{ }%
x\longmapsto \left\{
\begin{tabular}{ccc}
$0,$ &  & $x=0$ \\
$\infty ,$ &  & $x\neq 0$%
\end{tabular}%
\right.
\end{equation*}%
and define%
\begin{equation*}
x+y:=x\vee y,\quad x\cdot _{\phi }y:=\max \{\phi (x),y\}.
\end{equation*}%
The map $\phi $ preserves the join (which is maxima) and satisfies $\phi
^{2}=\phi .$ By Lemma \ref{phi(L)}, $\mathbb{W}[\infty ]_{\max }^{\phi }:=(%
\mathbb{W}[\infty ],\vee ,\cdot _{\phi })$ is a demiring. Clearly, $\mathbb{W%
}[\infty ]_{\max }^{\phi }$ is \emph{non-commutative} since, for example, we
have%
\begin{equation*}
1\cdot _{\phi }0=\max \{\phi (1),0\}=\max \{\infty ,0\}=\infty ;\text{ }%
0\cdot 1=\max \{\phi (0),1\}=\max \{0,1\}=1.
\end{equation*}%
Moreover, $\mathbb{W}[\infty ]_{\max }^{\phi }$ is \emph{not} a right
hemiring since, for example, $1\cdot _{\phi }0=\infty \neq 0.$

\textbf{Claim I:}\ Every left ideal $I$ contains $\infty .$ Pick any $a\in I$
and notice that%
\begin{equation*}
\infty =\max \{\infty ,a\}=\max \{\phi (1),a\}=1\cdot _{\phi }a\in I.
\end{equation*}

\textbf{Claim II:}\ Every right ideal $J$ contains $\infty .$ Pick any $a\in
J.$ If $a=0,$ then%
\begin{eqnarray*}
1 &=&\max \{0,1\}=\max \{\phi (0),1\}=0\cdot _{\phi }1\in J; \\
\infty &=&\max \{\infty ,1\}=\max \{\phi (1),1\}=1\cdot _{\phi }1\in J.
\end{eqnarray*}%
If $a\geq 1,$ then $\infty =\max \{\infty ,0\}=\max \{\phi (a),0\}=a\cdot
_{\phi }0\in J.$ So, $\mathbb{W}[\infty ]_{\max }^{\phi }$ is a \emph{%
non-commutative} completely meet demiring.$\blacksquare $
\end{ex}

\begin{ex}
\label{comp-L-not-R}Consider $\mathbb{W}$ with the usual order. Define with
\begin{equation*}
x+y=\max \{x,y\},\qquad x\cdot _{l}y=x\qquad (x,y\in S).
\end{equation*}%
Then $\mathbb{W}_{\max }^{\cdot _{l}}=(\mathbb{W};\max ,0;\cdot _{l})$ is an
infinite noncommutative left hemiring which is \emph{not} a right hemiring.
The only left (two-sided) ideal of $S$ is $\mathbb{W}_{\max }^{\cdot _{l}}.$
On the other hand, $\{0\}$ and $\{1\}$ are right ideals but $\{0\}\cap
\{1\}=\varnothing $ and $\{0\}+_{\text{set}}\{1\}=\{1\}\neq
\{0,1\}=\{0\}+\{1\}.$ So, $\mathbb{W}_{\max }^{\cdot _{l}}$ is completely
left-meet and left-join,\ but \emph{neither} right-meet \emph{nor}
right-join.$\blacksquare $
\end{ex}

\section{The Subtractive Closure}

\begin{punto}
Let $(S,+,\cdot )\ $be a demiring. For \emph{any} subset $A\subseteq S,$ we
set%
\begin{eqnarray*}
\overline{A} &:&=\{s\in S\text{ }|\text{ }s+a=a^{\prime }\text{ for some }%
a,a^{\prime }\in A\}; \\
\widetilde{A} &:&=\{s\in S\text{ }\mid \text{ }s+a\in A\text{ for some }a\in
A\Longrightarrow s\in A\}; \\
\underline{A} &:&=\{(x,y)\in S\times S\text{ }|\text{ }x+y\in A\};
\end{eqnarray*}%
We call a \emph{nonempty} subset $A\subseteq S$ \textbf{subtractive} (resp.
\textbf{additively strong) }iff $\overline{A}\subseteq A$ (resp. $\underline{%
A}\subseteq A\times A$). With $\mathfrak{K}(S)$ (resp. $\mathfrak{K}_{l}(S),$
$\mathfrak{K}_{r}(S)$) we denote the collection of subtractive two-sided
(resp. left, right) ideals of $S.$
\end{punto}

\begin{punto}
Let $(S,+,\cdot )\ $be a demiring and set%
\begin{eqnarray*}
\mathcal{S}(S) &:&=\{B\subseteq S\text{ }\mid \text{ }B\text{ is a
subtractive subset}\}; \\
\mathcal{S}^{+}(S) &:&=\{C\subseteq S\text{ }\mid \text{ }C\text{ is a
subtractive subset closed under addition}\}.
\end{eqnarray*}%
For any \emph{nonempty} subset $A\subseteq S,$ we set%
\begin{equation}
Cl_{S}(A):=\dbigcap\limits_{B\in \mathcal{S}(S),\text{ }A\subseteq B}B,\text{
}Cl_{S}^{+}(A):=\dbigcap\limits_{C\in \mathcal{S}^{+}(S),\text{ }A\subseteq
C}C,\text{ }E^{S}(A)=\dbigcap\limits_{I\in \mathfrak{K}(S),\text{ }%
A\subseteq I}I.  \label{Closures}
\end{equation}
\end{punto}

\begin{rem}
Let $(S,+,\cdot )\ $be a demiring. Despite $\overline{\varnothing }%
=\varnothing $ and $\underline{\varnothing }=\varnothing ,$ the empty set is
\emph{neither} subtractive \emph{nor} strong in our convention which follows
Golan \cite{Gol1999}.
\end{rem}

\begin{lem}
\label{sub-equiv}Let $(S,+,\cdot )\ $be a demiring and $A\subseteq S$ be a
\emph{nonempty} subset.

\begin{enumerate}
\item If $A$ is closed under addition, or $(S;+,0;\cdot )\ $is a
pre-hemiring and $0\in A,$ then $A\subseteq \overline{A}.$

\item If $A\subseteq B$ (and $B$ is subtractive), then $\overline{A}%
\subseteq \overline{B}$ ($\overline{A}\subseteq B$).

\item Assume that $A$ is closed under addition.

\begin{enumerate}
\item $\overline{A}$ is subtractive.

\item $\overline{\overline{A}}=\overline{A}.$

\item $\overline{A}$ is closed under addition.

\item $\overline{A}$ is the \emph{smallest} subtractive subset of $S$ that
contains $A.$
\end{enumerate}

\item If $(A_{\lambda })_{\lambda \in \Lambda }$ is a collection of \emph{%
nonempty} subsets of $S,$ then $\overline{\bigcap\limits_{\lambda \in
\Lambda }A_{\lambda }}\subseteq \bigcap\limits_{\lambda \in \Lambda }%
\overline{A_{\lambda }}$ (with the convention that the empty intersection is
$S$).

\item If $(A_{\lambda })_{\lambda \in \Lambda }$ is a collection of
subtractive subsets of $S$ with \emph{nonempty} intersection, then $%
\bigcap\limits_{\lambda \in \Lambda }A_{\lambda }$ is subtractive.

\item If $(A_{\lambda })_{\lambda \in \Lambda }$ is a collection of \emph{%
subtractive} subsets of $S$ that are closed under addition and have \emph{%
nonempty} intersection, then $\bigcap\limits_{\lambda \in \Lambda
}A_{\lambda }$ is subtractive and
\begin{equation*}
\overline{\bigcap\limits_{\lambda \in \Lambda }A_{\lambda }}%
=\bigcap\limits_{\lambda \in \Lambda }A_{\lambda }.
\end{equation*}
\end{enumerate}
\end{lem}

\begin{Beweis}
Let $(S,+,\cdot )\ $be a demiring and $\varnothing \neq A\subseteq S.$

\begin{enumerate}
\item If $A$ is closed under addition, then for every $a\in A$ we have $%
a+a\in A,$ i.e. $a\in \overline{A}.$ On the other hand, if $S$ is a
pre-hemiring and $0\in A,$ then $a+0\in A$ for every $a\in A$ and so $%
A\subseteq \overline{A}.$

\item Obvious.

\item Assume that $A$ is closed under addition.

\begin{enumerate}
\item Let $s\in \overline{\overline{A}}.$ Then $s+x=y$ for some $x,y\in
\overline{A}.$ Let $a,\widetilde{a},b,\widetilde{b}\in A$ be such that $x+a=%
\widetilde{a}$ and $y+b=\widetilde{b}.$ Then%
\begin{equation*}
s+(\widetilde{a}+b)=s+(x+a)+b=y+a+b=a+\widetilde{b}.
\end{equation*}%
Since $A$ is closed under addition, both $\widetilde{a}+b$ and $a+\widetilde{%
b}\in A$ whence $s\in \overline{A}.$ So, $\overline{\overline{A}}\subseteq
\overline{A},$ i.e. $\overline{A}$ is subtractive.

\item Since $A$ is closed under addition, we have $A\subseteq \overline{A}$
by (1) whence $\overline{A}\subseteq \overline{\overline{A}}$ by (2). It
follows by (a)\ that $\overline{A}=\overline{\overline{A}}.$

\item Let $s,t\in \overline{A}.$ Then there exist $a,\widetilde{a},b,%
\widetilde{b}\in A$ such that $s+a=\widetilde{a}$ and $t+b=\widetilde{b}.$
It follows that%
\begin{equation*}
(s+t)+(a+b)=(s+a)+(t+b)=\widetilde{a}+\widetilde{b}\in A.
\end{equation*}%
Since $A$ is closed under addition, we have $a+b,$ $\widetilde{a}+\widetilde{%
b}\in A$ and so $s+t\in \overline{A}.$

\item Let $A\subseteq C$ with $C$ a subtractive subset of $S.$ By (2), we
have\ $\overline{A}\subseteq \overline{C}\subseteq C.$
\end{enumerate}

\item Assume w.l.o.g. that $\overline{\bigcap\limits_{\lambda \in \Lambda
}A_{\lambda }}\neq \varnothing $ and let $s\in \overline{\bigcap\limits_{%
\lambda \in \Lambda }A_{\lambda }}.$ Then there exist $a,\widetilde{a}\in
\bigcap\limits_{\lambda \in \Lambda }A_{\lambda }$ such that $s+a=\widetilde{%
a}.$ It follows that $s\in \overline{A_{\lambda }}$ for each $\lambda \in
\Lambda ,$ i.e. $s\in \bigcap\limits_{\lambda \in \Lambda }\overline{%
A_{\lambda }}.$

\item By the assumption and (4), we have $\overline{\bigcap\limits_{\lambda
\in \Lambda }A_{\lambda }}\subseteq \bigcap\limits_{\lambda \in \Lambda }%
\overline{A_{\lambda }}\subseteq \bigcap\limits_{\lambda \in \Lambda
}A_{\lambda }.$ So, $\bigcap\limits_{\lambda \in \Lambda }A_{\lambda }$ is
subtractive.

\item Notice that $\bigcap\limits_{\lambda \in \Lambda }A_{\lambda }$ is
closed under addition and so it follows by (5) and (1) that $\overline{%
\bigcap\limits_{\lambda \in \Lambda }A_{\lambda }}\subseteq
\bigcap\limits_{\lambda \in \Lambda }A_{\lambda }\subseteq \overline{%
\bigcap\limits_{\lambda \in \Lambda }A_{\lambda }},$ whence $\overline{%
\bigcap\limits_{\lambda \in \Lambda }A_{\lambda }}=\bigcap\limits_{\lambda
\in \Lambda }A_{\lambda }.\blacksquare $
\end{enumerate}
\end{Beweis}

\begin{rems}
\label{rem-closure}Let $(S,+,\cdot )$ be a demiring and $A\subseteq S$ a
\emph{nonempty} subset.

\begin{enumerate}
\item If $S$ is a pre-hemiring, then $0_{S}\in \overline{A}.$

\item $\widetilde{A}=(S\backslash \overline{A})\cup A.$ We prove that the
complements of the sets on both sides are equal. Notice that $s\in
S\backslash \widetilde{A}$ if and only if $s+a\in A$ for some $a\in A$ but $%
s\notin A$ if and only if $s\in \overline{A}\cap S\backslash A$ (which is
the complement of $A\cup (S\backslash \overline{A})$ in $S$).

\item $A$ is subtractive if and only if $\widetilde{A}=S.$

\item $A\cup \overline{A}\subseteq Cl_{S}(A)\subseteq Cl_{S}^{+}(A)\subseteq
E^{S}(A).$

\item $Cl_{S}^{+}(A)$ is subtractive and satisfies $\overline{Cl_{S}^{+}(A)}%
=Cl_{S}^{+}(A)$ by Lemma \ref{sub-equiv} (6) and (3).

\item Let $T\subseteq S$ a sub-demiring and $A\subseteq T.$ Then $\overline{A%
}_{T}\subseteq \overline{A}_{S}$ (where the subscript is used to indicate
the mother demiring). It follows that if $A$ is subtractive as a subset of $%
S,$ then $A$ is subtractive as a subset of $T.$
\end{enumerate}
\end{rems}

\begin{prop}
\label{subt-char}Let $(S,+,\cdot )\ $be a demiring.

\begin{enumerate}
\item If $A\subseteq S$ is a \emph{nonempty} subset closed under addition,
then $\overline{A}=Cl_{S}(A)=Cl_{S}^{+}(A).$

\item Let $I\subseteq S$ be a two sided ideal (resp. left ideal, right
ideal), then $\overline{I}=Cl_{S}(I)=Cl_{S}^{+}(I)=E^{S}(I)$ (resp. $%
\overline{I}=Cl_{S}(I)=Cl_{S}^{+}(I)=E_{l}^{S}(I),$ $\overline{I}%
=Cl_{S}(I)=Cl_{S}^{+}(I)=E_{r}^{S}(I)$).
\end{enumerate}
\end{prop}

\begin{Beweis}
Let $S$ be a demiring.

\begin{enumerate}
\item Assume that $\varnothing \neq A\subseteq S$ is closed under addition.
Since $A$ is closed under addition, it follows from Lemma \ref{sub-equiv}
(3) that $\overline{A}$ is an additively closed subtractive subset of $S$
than contains $A.$ The minimality of $Cl_{S}^{+}(A)$ implies $%
Cl_{S}^{+}(A)\subseteq \overline{A}.$ On the other hand, every subtractive
subset of $S$ that contains $A$ contains $\overline{A}$ as well and so $%
\overline{A}\subseteq Cl_{S}(A).$ So, $\overline{A}\subseteq
Cl_{S}(A)\subseteq Cl_{S}^{+}(A)\subseteq \overline{A},$ whence all three
sets are equal.

\item This follows from (1), the fact that $\overline{I}\ $is an ideal of $S$
for every ideal $I$ of $S,$ and the fact that $E^{S}(I)$ is the \emph{%
smallest} subtractive ideal that contains $I.\blacksquare $
\end{enumerate}
\end{Beweis}

\begin{cor}
\label{char-subtractive}Let $(S,+,\cdot )\ $be a demiring.

\begin{enumerate}
\item A \emph{nonempty} subset $A\subseteq S$ closed under addition is
subtractive if and only if $Cl_{S}^{+}(A)=A.$

\item A two-sided (resp. left, right)\ ideal $I\subseteq S$ is subtractive
if and only if $E^{S}(I)=I$ (resp. $E_{l}^{S}(I)=I,$ $E_{r}^{S}(I)=I$).
\end{enumerate}
\end{cor}

It seems that part of the confusion in the literature about the \emph{%
subtractive closure} resulted from mixing between these sets $\overline{A},$
$\widetilde{A},$ $Cl_{S}(A),$ $Cl_{S}^{+}(A)\ $and $E^{S}(A).$ We believe
that excluding the empty subset is enough to make the following definition
of the subtractive closure \emph{the natural} one.

\begin{punto}
Let $(S,+,\cdot )\ $be a demiring and $A\subseteq S$ a \emph{nonempty}
subset. We define the \textbf{subtractive closure} of $A$ as%
\begin{equation*}
Cl_{S}(A):=\dbigcap\limits_{B\in \mathcal{S}(S),\text{ }A\subseteq B}B,
\end{equation*}%
i.e. the \emph{smallest} subtractive subset of $S$ that contain $A.$
Clearly, $A$ is subtractive if and only if $Cl_{S}(A)=A.$
\end{punto}

Golan \cite[p. 75]{Gol1999} defined the subtractive closure of \emph{any}
subset $A$ of a semiring $S$ as $E^{S}(A).$ There are indeed many
subtractive subsets of a semiring $S$ with $A\varsubsetneqq E^{S}(A).$

Straightforward calculations give us the following result:

\begin{lem}
\label{sub-W-N}Let $\mathbb{W}=\{0,1,2,\cdots \}$ be the semiring of \emph{%
whole numbers} with their usual addition and multiplication, and $\mathbb{N}%
=\{1,2,3,\cdots \}$ be its unital subdemiring of \emph{natural numbers}.

\begin{enumerate}
\item Let $\varnothing \neq A\subseteq \mathbb{W}$ and set $d:=\gcd
(A\backslash \{0\})$ if $A$ has a positive integer, and $d=0$ if $A=\{0\}.$

\begin{enumerate}
\item $\overline{A}_{\mathbb{W}}=\{b-a:a,b\in A,\ a\leq b\}.$

\item $\func{Cl}_{\mathbb{W}}(A)=\left\{
\begin{tabular}{lll}
$\{kd\mid k\in \mathbb{W},$ $kd\leq \mathrm{Max}(A)\},$ &  & $A$ is bounded
\\
$d\mathbb{W},$ &  & $A$ is unbounded%
\end{tabular}%
\right. $

\item $\func{Cl}_{\mathbb{W}}^{+}(A)=E^{\mathbb{W}}(A)=d\mathbb{W}.$
\end{enumerate}

\item Let $\varnothing \neq A\subseteq \mathbb{N}$ and set $d:=\gcd (A).$

\begin{enumerate}
\item $\overline{A}_{\mathbb{N}}=\{b-a:a,b\in A,\ a<b\}.$

\item $\func{Cl}_{\mathbb{N}}(A)=\left\{
\begin{tabular}{lll}
$\{kd\mid k\in \mathbb{N},$ $kd\leq \mathrm{Max}(A)\},$ &  & $A$ is bounded
\\
$d\mathbb{N},$ &  & $A$ is unbounded%
\end{tabular}%
\right. $

\item $\func{Cl}_{\mathbb{N}}^{+}(A)=E^{\mathbb{N}}(A)=d\mathbb{N}.$
\end{enumerate}
\end{enumerate}
\end{lem}

Among other things, we show below that for a nonempty subset $A$ of a
semiring $S$ the \emph{closure of }$A$ \emph{under addition} cannot be
dropped from the assumptions of Proposition \ref{subt-char} or the relevant
statements of Lemma \ref{sub-equiv}.

\begin{exs}
\label{W-different}Consider the commutative semiring $(\mathbb{W};+,0;\times
,1)$ of \emph{whole numbers} with the usual addition and multiplication and
its unital subdemiring $(\mathbb{N};+;\times ,1)$ of \emph{natural numbers}.%
\begin{equation*}
\begin{tabular}{|l|l|l|l|l|l|l|l|}
\hline
$S$ & $A$ & $\overline{A}_{S}$ & $\overline{\overline{A}}_{S}$ & $\widetilde{%
A}_{S}$ & $Cl_{S}(A)$ & $Cl_{S}^{+}(A)$ & $E^{S}(A)$ \\ \hline
$\mathbb{W}$ & $\{0\}$ & $\{0\}$ & $\{0\}$ & $\mathbb{W}$ & $\{0\}$ & $\{0\}$
& $\{0\}$ \\ \hline
$\mathbb{N}$ & $\{1\}$ & $\varnothing $ & $\varnothing $ & $\mathbb{N}$ & $%
\{1\}$ & $\mathbb{N}$ & $\mathbb{N}$ \\ \hline
$\mathbb{W}$ & $\{0,2\}$ & $\{0,2\}$ & $\{0,2\}$ & $\mathbb{W}$ & $\{0,2\}$
& $2\mathbb{W}$ & $2\mathbb{W}$ \\ \hline
$\mathbb{W}$ & $\{1,2\}$ & $\{0,1\}$ & $\{0,1\}$ & $\mathbb{N}$ & $\{0,1,2\}$
& $\mathbb{W}$ & $\mathbb{W}$ \\ \hline
$\mathbb{N}$ & $\{1,2\}$ & $\{1\}$ & $\varnothing $ & $\mathbb{N}$ & $%
\{1,2\} $ & $\mathbb{N}$ & $\mathbb{N}$ \\ \hline
$\mathbb{W}$ & $\mathbb{N}$ & $\mathbb{W}$ & $\mathbb{W}$ & $\mathbb{N}$ & $%
\mathbb{W}$ & $\mathbb{W}$ & $\mathbb{W}$ \\ \hline
$\mathbb{N}$ & $\mathbb{N}$ & $\mathbb{N}$ & $\mathbb{N}$ & $\mathbb{N}$ & $%
\mathbb{N}$ & $\mathbb{N}$ & $\mathbb{N}$ \\ \hline
$\mathbb{W}$ & $2\mathbb{W}$ & $2\mathbb{W}$ & $2\mathbb{W}$ & $\mathbb{W}$
& $2\mathbb{W}$ & $2\mathbb{W}$ & $2\mathbb{W}$ \\ \hline
$\mathbb{N}$ & $2\mathbb{N}$ & $2\mathbb{N}$ & $2\mathbb{N}$ & $\mathbb{N}$
& $2\mathbb{N}$ & $2\mathbb{N}$ & $2\mathbb{N}$ \\ \hline
$\mathbb{W}$ & $\{0,2,5\}$ & $\{0,2,3,5\}$ & $\{0,1,2,3,5\}$ & $\mathbb{W}%
\backslash \{3\}$ & $\{0,1,2,3,4,5\}$ & $\mathbb{W}$ & $\mathbb{W}$ \\ \hline
$\mathbb{W}[x]$ & $\{1\}$ & $\{0\}$ & $\{0\}$ & $\mathbb{W}[x]\backslash
\{0\}$ & $\{0,1\}$ & $\mathbb{W}$ & $\mathbb{W}[x]$ \\ \hline
\end{tabular}%
\end{equation*}

\begin{enumerate}
\item $A=\{0,2\}\subset \mathbb{W}$ is subtractive but $\{0,2\}%
\varsubsetneqq E^{\mathbb{W}}(\{0,2\})!$

\item Let $A=\{1,2\}.$ Then $\overline{\{1,2\}}_{\mathbb{N}}=\{1\}\subseteq
\{1,2\}$ whence $\{1,2\}$ is a subtractive subset of $\mathbb{N}$. On the
other hand, $\{1,2\}\parallel \overline{\{1,2\}}_{\mathbb{W}};$ in
particular, $\{1,2\}$ is \emph{not} a subtractive subset of $\mathbb{W}.$
This shows that the converse of Remark \ref{rem-closure} (6)\ is \emph{not}
true in general.

\item For $A=\{2,5\},$ we have $A\cup \overline{A}\varsubsetneqq Cl_{\mathbb{%
W}}(A)\varsubsetneqq Cl_{\mathbb{W}}^{+}(A).$

\item For $A=\{1,2\},$ we have $A\cup \overline{A}=Cl_{\mathbb{W}%
}(A)\varsubsetneqq Cl_{\mathbb{W}}^{+}(A).$

\item For $A=\{0,2,5\},$ we have $A\varsubsetneqq \overline{A}_{\mathbb{W}%
}\varsubsetneqq \overline{\overline{A}}_{\mathbb{W}}\varsubsetneqq Cl_{%
\mathbb{W}}(A)\varsubsetneqq Cl_{\mathbb{W}}^{+}(A).$ We notice that \emph{%
neither} $A$ \emph{nor} $\overline{A}$ is subtractive.

\item For $A=\{1\},$ we have $A\parallel \overline{A}_{\mathbb{W}%
[x]}\varsubsetneqq Cl_{\mathbb{W}[x]}(A)\varsubsetneqq Cl_{\mathbb{W}%
[x]}^{+}(A)\varsubsetneqq E^{\mathbb{W}[x]}(A).\blacksquare $
\end{enumerate}
\end{exs}

\begin{punto}
Let $(S,+,\cdot )$ be a demiring. With a two-sided (resp. left, right)$\ k$%
\textbf{-ideal}, we mean one which is subtractive. Indeed, $S$ is a $k$%
-ideal of $S,$ and if $S$ is a hemiring (resp. right hemiring, left
hemiring), then $\{0_{S}\}\ $is a $k$-ideal (resp. left $k$-ideal, right $k$%
-ideal) of $S.$ We say that $S$ is \textbf{bi-subtractive}\emph{\ }(resp.
\textbf{left subtractive}, \textbf{right subtractive})\ iff every two-sided
(resp. left, right) ideal\ of $S$ is subtractive, and call $S$ a \textbf{%
subtractive semiring} iff $S$ is left subtractive and right subtractive.
\end{punto}

\bigskip

For any ring $R,$ every two-sided (resp. left, right)\ ideal of $R$ is
subtractive and the classes $\mathfrak{K}(R)=\mathfrak{I}(R)\ $(resp. $%
\mathfrak{K}_{l}(R)=\mathfrak{I}_{l}(R),$ $\mathfrak{K}_{r}(R)=\mathfrak{I}%
_{r}(R)$) are \emph{complete} lattices with meet the intersection and join
the addition.

\begin{lem}
\label{arbit-sum}Let $S$ be a demiring and $(A_{\lambda })_{\lambda \in
\Lambda }$ be a \emph{nonempty} collection of two-sided (resp. left, right)
ideals of $S.$

\begin{enumerate}
\item $\sum\limits_{\lambda \in \Lambda }\overline{A_{\lambda }}\subseteq
\overline{\sum\limits_{\lambda \in \Lambda }A_{\lambda }}.$

\item $\overline{\sum\limits_{\lambda \in \Lambda }\overline{A_{\lambda }}}=%
\overline{\sum\limits_{\lambda \in \Lambda }A_{\lambda }}.$

\item If $(A_{\lambda })_{\lambda \in \Lambda }$ is directed by inclusion,
then $\overline{\bigcup\limits_{\lambda \in \Lambda }A_{\lambda }}%
=\bigcup\limits_{\lambda \in \Lambda }\overline{A_{\lambda }}.$
\end{enumerate}
\end{lem}

\begin{Beweis}
\begin{enumerate}
\item Let $s\in \sum\limits_{\lambda \in \Lambda }\overline{A_{\lambda }}.$
Then $s=\sum\limits_{\lambda \in F}s_{\lambda }$ for some $\varnothing \neq F%
\underset{\text{finite}}{\subseteq }\Lambda .$ For each $\lambda \in F,$
there exist $a_{\lambda },$ $\widetilde{a}_{\lambda }\in A_{\lambda }$ such
that $s_{\lambda }+a_{\lambda }=\widetilde{a}_{\lambda }.$ Setting $%
s:=\sum\limits_{\lambda \in F}s_{\lambda }\in S,$ $a:=\sum\limits_{\lambda
\in F}a_{\lambda }\in \sum A_{\lambda }$ and $\widetilde{a}%
:=\sum\limits_{\lambda \in F}\widetilde{a}_{\lambda }\in \sum A_{\lambda },$
it follows that%
\begin{equation*}
s+a=\sum\limits_{\lambda \in F}s_{\lambda }+\sum\limits_{\lambda \in
F}a_{\lambda }=\sum_{\lambda \in F}(s_{\lambda }+a_{\lambda })=\sum_{\lambda
\in F}\widetilde{a}_{\lambda }=\widetilde{a},
\end{equation*}%
i.e. $s\in \overline{\sum\limits_{\lambda \in \Lambda }A_{\lambda }}.$

\item Since $A_{\lambda }$ is closed under addition for each $\lambda \in
\Lambda ,$ we have $A_{\lambda }\subseteq \overline{A_{\lambda }}$ for each $%
\lambda \in \Lambda $ whence $\sum\limits_{\lambda \in \Lambda }A_{\lambda
}\subseteq \sum\limits_{\lambda \in \Lambda }\overline{A_{\lambda }}$ and so
$\overline{\sum\limits_{\lambda \in \Lambda }A_{\lambda }}\subseteq
\overline{\sum\limits_{\lambda \in \Lambda }\overline{A_{\lambda }}}.$ On
the other hand, we have $\sum\limits_{\lambda \in \Lambda }\overline{%
A_{\lambda }}\subseteq \overline{\sum\limits_{\lambda \in \Lambda
}A_{\lambda }}$ by (1), whence $\overline{\sum\limits_{\lambda \in \Lambda }%
\overline{A_{\lambda }}}\subseteq \overline{\overline{\sum\limits_{\lambda
\in \Lambda }A_{\lambda }}}\overset{\text{Lemma \ref{sub-equiv} (3)}}{=}%
\overline{\sum\limits_{\lambda \in \Lambda }A_{\lambda }}.$

\item Assume that $(A_{\lambda })_{\lambda \in \Lambda }$ is directed by
inclusion. Then $U:=\bigcup\limits_{\lambda \in \Lambda }A_{\lambda }$ is a
two-sided (resp. left, right)\ ideal. Let $x\in \overline{U}.$ Then $x+a=b$
for some $a,b\in \bigcup\limits_{\lambda \in \Lambda }A_{\lambda }$, say $%
a\in A_{\alpha }$ and $b\in A_{\beta }$ for some $\alpha ,\beta \in \Lambda
. $ Since $(A_{\lambda })_{\lambda \in \Lambda }$ is directed, there exists $%
\gamma \in \Lambda $ such that $A_{\alpha }\cup A_{\beta }\subseteq
A_{\gamma }.$ So, $x\in \overline{A_{\gamma }}.$ So, $\overline{U}\subseteq
\bigcup\limits_{\lambda \in \Lambda }\overline{A_{\lambda }}.$ On the other
hand, $A_{\lambda }\subseteq U$ whence $\overline{A_{\lambda }}\subseteq
\overline{U}$ for every $\lambda \in \Lambda $ and so $\bigcup\limits_{%
\lambda \in \Lambda }\overline{A_{\lambda }}\subseteq \overline{U}%
.\blacksquare $
\end{enumerate}
\end{Beweis}

\section{Modular Semirings}

\bigskip

If $R$ is a ring, then the complete lattices $\mathfrak{I}(R)$ (resp. $%
\mathfrak{I}_{l}(R),$ $\mathfrak{I}_{r}(R)$) are \emph{modular }(but \emph{%
not necessarily} distributive). This is not the case for arbitrary \emph{%
proper} semirings. For example, the lattice $\mathfrak{I}(\mathbb{W})$ is
nonmodular \cite[Example 6.36]{Gol1999}, and for any semiring $S:$ the
lattice $\mathfrak{I}_{l}(S[x])$ of left ideals of the polynomial semiring
is modular if and only if $S$ is ring \cite{AA1994}.

\bigskip

\begin{lem}
\label{complete-dem}Let $(S,+,\cdot )\ $be a demiring. Define for any
two-sided (resp. left, right)\ ideals $I,J$ of $S:$%
\begin{eqnarray}
I+J &:&=(I\cup J)\cup (I+_{\text{Set}}J)  \label{I+J} \\
&:&=\{a,\text{ }b,\text{ }a+b\text{ }\mid \text{ }a\in I,\text{ }b\in J\}.
\notag
\end{eqnarray}

\begin{enumerate}
\item $(\mathfrak{I}(S),+)$ (resp. $(\mathfrak{I}_{l}(S),+),$ $(\mathfrak{I}%
_{r}(S),+)$) is a join-semilattice closed under arbitrary \emph{nonempty}
joins.

\item $(\mathfrak{I}(S),\cap ,+)$ is a lattice that is \emph{bounded} as a
meet-semilattice with top $S.$

\item If $S$ is a completely meet (resp. a completely left-meet, completely
right-meet) demiring, then $(\mathfrak{I}(S),\cap ,+)$ (resp. $(\mathfrak{I}%
_{l}(S),\cap ,+),$ $(\mathfrak{I}_{r}(S),\cap ,+)$) is a complete lattice
with bottom the \emph{empty sum} defined as $\bigcap\limits_{I\in \mathfrak{I%
}(S)}I$ (resp. $\bigcap\limits_{I\in \mathfrak{I}_{l}(S)}I,$ $%
\bigcap\limits_{I\in \mathfrak{I}_{r}(S)}I$), and top the empty intersection
identified with $S.$
\end{enumerate}
\end{lem}

\begin{rem}
\label{lr-H}Let $(S;+,0;\cdot )$ be a pre-hemiring.

\begin{enumerate}
\item $\bigcap\limits_{A\in \mathcal{S}(S)}A=\{0\}.$

\item If $S$ is a hemiring (resp. left hemiring, right hemiring), then $0\in
\bigcap\limits_{I\in \mathfrak{I}(S)}I$ (resp. $0\in \bigcap\limits_{I\in
\mathfrak{I}_{l}(S)}I,$ $0\in \bigcap\limits_{I\in \mathfrak{I}_{r}(S)}I$)
whence $S$ is completely bi-meet (resp. completely left-meet, completely
right-meet).

\item $S$ is a left-hemiring $\Longleftrightarrow $ $\bigcap\limits_{I\in
\mathfrak{K}_{r}(S)}I=\{0\}.$

\item $S$ is a right-hemiring $\Longleftrightarrow $ $\bigcap\limits_{I\in
\mathfrak{K}_{l}(S)}I=\{0\}.$

\item $S$ is a hemiring $\Longleftrightarrow $ $\bigcap\limits_{I\in
\mathfrak{K}(S)}I=\{0\}.$
\end{enumerate}
\end{rem}

The following example shows that the class $\mathfrak{I}_{l}(S)$ of left
ideals of a non-commutative demiring may fail closure under intersection,
whence not necessarily a lattice with this meet.

\begin{ex}
\label{left-no-meet}Let $S=\{a,b,t\}$ be the demiring defined on the $V$%
-shaped join-semilattice as follows%
\begin{equation*}
S:a,b<t,\quad a\parallel b;\text{ }x+y=x\vee y\text{ and }x\cdot _{r}y=y.
\end{equation*}%
Then $\{a\}$ and $\{b\}$ are left ideals of $S,$ but $\{a\}\cap
\{b\}=\varnothing ,$ \emph{not} a left ideal of $S.\blacksquare $
\end{ex}

\begin{defn}
We say that a demiring $(S,+,\cdot )$ is

\textbf{bi-modular} (resp. \textbf{left modular}, \textbf{right modular})
iff $(\mathfrak{I}(S),+)$ (rep. $(\mathfrak{I}_{l}(S),+),$ $(\mathfrak{I}%
_{r}(S),+)$)\ is a modular join-semilattice;

\textbf{modular} iff $S$ is left modular and right modular;

\textbf{bi-distributive} (resp. \textbf{left distributive}, \textbf{right
distributive}) iff $(\mathfrak{I}(S),+)$ (rep. $(\mathfrak{I}_{l}(S),+),$ $(%
\mathfrak{I}_{r}(S),+)$)\ is a distributive join-semilattice;

\textbf{distributive} iff $S$ is left distributive and right distributive.
\end{defn}

\bigskip

\begin{rem}
Let $(S,+,\cdot )$ be a demiring. Then $(\mathfrak{I}(S),\cap ,+)$ is a
lattice. By \ref{mod-lat-sem}, $(\mathfrak{I}(S),+)$ is a modular
join-semilattice if and only if $(\mathfrak{I}(S),\cap )$ is a modular
meet-semilattice if and only if $(\mathfrak{I}(S),\cap ,+)$ is a modular
lattice. The class $\mathfrak{I}_{l}(S)$ ($\mathfrak{I}_{r}(S)$) is \emph{not%
} necessarily closed under intersection as we saw in Example \ref%
{left-no-meet}. However, if $S$ is a left-meet demiring (right-meet
demiring), then $(\mathfrak{I}_{l}(S),\cap ,+)$ ($(\mathfrak{I}_{r}(S),\cap
,+)$) is a lattice, and in this case:\ $(\mathfrak{I}_{l}(S),+)$ ($(%
\mathfrak{I}_{r}(S),+)$) is a modular join-semilattice if and only if $(%
\mathfrak{I}_{l}(S),\cap )$ ($(\mathfrak{I}_{r}(S),\cap )$) is a modular
meet-semilattice if and only if $(\mathfrak{I}_{l}(S),\cap ,+)$ ($(\mathfrak{%
I}_{r}(S),\cap ,+)$) is a modular lattice. This shows that our definition of
modularity is not only the \emph{most general} one as it applies to
arbitrary demirings that are not necessarily left-meet (right-meet) but also
the \emph{optimal }one since it is consistent with the dual definition of
modular meet-semilattices as well as modular lattices in case these make
sense.
\end{rem}

\bigskip

\begin{prop}
\label{hemiring-join}\emph{(\cite{Abu2026})}\ Let $(L,\vee )$ be a bounded
join-semilattice and consider its lattice of \emph{order ideals}%
\begin{equation*}
\func{Idl}(L)=\{\varnothing \neq J\subseteq \text{ }L\text{ }\mid \text{ }%
a\vee b\in J\Longleftrightarrow a,b\in J\}.
\end{equation*}

\begin{enumerate}
\item Fix $c\in L.$ We have a structure of a \emph{non-unital} additively
idempotent commutative demiring on $D_{\vee }^{c}(L):=(L,\vee ,\cdot _{c})$
under the following operations%
\begin{equation*}
x+y:=x\vee y,\qquad x\cdot _{c}y=c\quad \text{for all }x,y\in L.
\end{equation*}

Moreover, we have%
\begin{equation*}
\mathfrak{I}(D_{\vee }^{c}(L))=\{I\subseteq L\text{ }\mid \text{ }c\in I%
\text{ and }I\text{ is closed under }\vee \};
\end{equation*}

\item $H_{\vee }(L):=(L;\vee ,c;\cdot _{c})$ is a \emph{non-unital} hemiring
if and only if $L$ is bounded with bottom $0$ and $c=0.$

\item Let $(L,\vee ,0)$ be bounded with top $1\neq 0$ and define%
\begin{equation}
x+y:=x\vee y,\quad \text{ }x\cdot _{\vee }y:=%
\begin{cases}
x, & y=1, \\
y, & x=1, \\
0, & x\neq 1\neq y.%
\end{cases}%
\end{equation}%
Then $S_{\vee }(L):=(L;\vee ,0;\cdot _{\vee },1)$ is a semiring if and only
if the top $1$ is join-irreducible.$\blacksquare $
\end{enumerate}
\end{prop}

\begin{thm}
\label{id-modular}Let $(L,\vee )$ be a join-semilattice. Fix $c\in L,$ set%
\begin{equation*}
\func{Re}(L)=\{x\vee y\text{ }\mid \text{ }x\parallel y\}.
\end{equation*}%
and consider the demiring $D_{\vee }^{c}(L):=(L,\vee ,\cdot _{c}).\ $The
following are equivalent:

\begin{enumerate}
\item $\mathfrak{I}(D_{\vee }^{c}(L))$ is distributive;

\item $\mathfrak{I}(D_{\vee }^{c}(L))$ is modular;

\item $U_{c}:=[c,\uparrow )$ is a chain and $\func{Re}(L)\subseteq U_{c}.$
\end{enumerate}

Under these equivalent conditions, we have $I\vee J=I\cup J$ for any ideal
pair $\{I,J\}$ of ideals of $D_{\vee }^{c}(L).$
\end{thm}

\begin{Beweis}
Fix $c\in L.$

$(1\Longrightarrow 2)\ $is obvious.

$(2\Longrightarrow 3)$ Assume that $\mathfrak{I}(D_{\vee }^{c}(L))$ is
modular.

\begin{itemize}
\item $U_{c}$ is a chain.

Suppose $U_{c}$ were \emph{not} a chain. Then there exists $u,v\in U_{c}$
such that $u\parallel v.$ Set $w:=u\vee v.$ Consider the ideals $A:=\{c,u\},$
$B:=\{c,v\},$ $C=\{c,u,w\}$ of $D_{\vee }^{c}(L)$ and notice that $%
A\varsubsetneqq C.$ Since $\mathfrak{I}(D_{\vee }^{c}(L))$ is modular, we
have%
\begin{eqnarray*}
A+(B\cap C) &=&\{c,u\}\cup \{c\}=A; \\
(A+B)\cap C &=&\{c,u,v,w\}\cap \{c,u,w\}=\{c,u,w\}=C,
\end{eqnarray*}%
whence $A+(B\cap C)\neq (A+B)\cap C,$ a contradiction to the assumption that
$\mathfrak{I}(D_{\vee }^{c}(L))$ is modular.

\item $\func{Re}(L)\subseteq U_{c}.$

Suppose $\func{Re}(L)\nsubseteqq U_{c}.$ Then there exist $x,y\in L$ with $%
z:=x\vee y\notin \lbrack c\uparrow ).$ Set%
\begin{eqnarray*}
p &:&=c\vee x,\qquad q:=c\vee y,\qquad r:=c\vee z \\
A &:&=\{c,x,p\},\quad B:=\{c,y,q\},\quad C=\{c,x,p,z,r\}.\quad
\end{eqnarray*}%
Notice that%
\begin{equation*}
c\vee z=r,\qquad x\vee z=z,\qquad p\vee z=r,
\end{equation*}%
and that $r$ is above every element of $C.$

\textbf{Claim I:}\ $z\notin A\cup B.$ Since $x\parallel y,$ we have $x<z$
and $y<z.$ Furthermore, $z\notin \{c,p,q\}\ $since $c\leq c,p,q$ whereas $%
c\nleq z.$

Moreover, $z<r:$ Otherwise, $z\leq r=c\vee z,$ whence $c\leq z,$ a
contradiction.

Now, $z=x\vee y\in A+B$ and%
\begin{equation*}
r=c\vee (x\vee y)=(c\vee x)\vee y=p\vee y\in A+B.
\end{equation*}%
Since $A\subseteq A+B,$ it follows that $C=A\cup \{z,r\}\subseteq A+B$
whence $(A+B)\cap C=C.$ \textbf{Claim II:}\ $B\cap C\subseteq A\cup \{r\}.$
Notice that $y\notin C:$ $y\neq c$ (otherwise $z=x\vee c\in U_{c}$), $y\neq
x $ and $y\neq p$ (since $x\leq p$ and $x\parallel y$), and $y<z\leq r$
excludes $y=z$ and $y=r$. Also $q\neq z$ because $c\leq q$ but $c\not\leq z$%
. So, $B\cap C\subseteq \{c,x,p,r\}\subseteq A\cup \{r\}.$

Since $A$ is $\vee $-closed and $r$ is above every element of $A$, the set $%
A\cup \{r\}$ is $\vee $-closed whence $A+(B\cap C)\subseteq A\cup \{r\}.$
Since $z\notin A\cup \{r\},$ we conclude that $z\notin A+(B\cap C).$ It
follows that $A+(B\cap C)\neq (A+B)\cap C,$ a contradiction to the
assumption that $\mathfrak{I}(D_{\vee }^{c}(L))$ is modular.
\end{itemize}

$(3\Longrightarrow 1)$ Let $I,J$ be ideals of $D_{\vee }^{c}(L).$ Let $x\in
I,$ $y\in J$ and set $z:=x\vee y$. If $x\leq y$ then $z=y\in J$; if $y\leq x$
then $z=x\in I.$ Suppose $x\parallel y$. Then $z\in \mathrm{Re}(L)\subseteq
U_{c}$ whence $c\leq z$. Set $x^{\prime }:=x\vee c\in I$ and $y^{\prime
}:=y\vee c\in J$ (both ideals contain $c$ and are $\vee $-closed). Both lie
in the chain $U_{c}$; say $x^{\prime }\leq y^{\prime }$ (the other case is
symmetric). Then $z=x\vee y\leq x^{\prime }\vee y^{\prime }=y^{\prime }$,
while $y^{\prime }=y\vee c\leq z$ because $y\leq z$ and $c\leq z$. Hence, $%
z=y^{\prime }\in J$. Thus $I+_{\text{set}}J\subseteq I\cup J$, i.e.\ $%
I+J=I\cup J.$ Since $(\mathfrak{I}(D_{\vee }^{c}(L)),\cap ,\cup )$ is a
sublattice of the \emph{distributive} power-set lattice $\mathcal{P}(L),$
whence distributive.$\blacksquare $
\end{Beweis}

\begin{cor}
\label{L-mod}Let $(L,\vee ,0)$ be a bounded join-semilattice.

\begin{enumerate}
\item Consider the hemiring $H_{\vee }(L):=(L;\vee ,0;\cdot _{0}).\ $The
following are equivalent:

\begin{enumerate}
\item $\mathfrak{I}(H_{\vee }(L))$ is distributive;

\item $\mathfrak{I}(H_{\vee }(L))$ is modular;

\item $L$ is a chain.
\end{enumerate}

\item Assume that $L$ has a join-irreducible top $1\neq 0$ and consider the
semiring $S_{\vee }(L):=(L;\vee ,0;\cdot _{\vee },1).\ $The following are
equivalent:

\begin{enumerate}
\item $\mathfrak{I}(S_{\vee }(L))$ is distributive;

\item $\mathfrak{I}(S_{\vee }(L))$ is modular;

\item $L$ is a chain.
\end{enumerate}
\end{enumerate}
\end{cor}

The following example shows that the condition on $\func{Re}(L)\subseteq
U_{c}$ cannot be dropped from (3) in Theorem \ref{id-modular}, and
illustrates Corollary \ref{L-mod}.

\begin{ex}
\label{Re(L)}Consider the four-element Boolean lattice $B_{2}=\{e,a,b,t\}$
which satisfies%
\begin{equation*}
B_{2}:e<a<t,\qquad e<b<t,\qquad a\parallel b.
\end{equation*}%
Adjoint $1^{\sharp }\notin B_{2}$ to this lattice and declare $x<1^{\sharp }$
for every $x\in B_{2},$ so that $1^{\sharp }\neq e$ is a join-irreducible
top of $B_{2}^{\sharp }:=B_{2}\sqcup \{1^{\sharp }\}.$

\begin{itemize}
\item Let $c:=1^{\sharp }.$ Notice that $U_{1^{\sharp }}:=[1^{\sharp
}\uparrow )=\{1^{\sharp }\}$ is \emph{trivially} a chain. Consider the
ideals $A=\{a,1^{\sharp }\},$ $B=\{b,1^{\sharp }\},$ $C=\{a,t,1^{\sharp }\}.$
Notice that $A+B=\{a,b,t,1^{\sharp }\}$ and $B\cap C=\{1^{\sharp }\}.$ Then
we have $A\varsubsetneqq C\subseteq A+B,$ while%
\begin{equation*}
A+(B\cap C)=A\neq C=(A+B)\cap C,
\end{equation*}%
i.e. $\mathfrak{I}(D_{\vee }^{1^{\sharp }}(B_{2}^{\sharp }))$ is \emph{%
nonmodular}. The defect results from failing to have $\func{Re}(L)\subseteq
U_{1^{\sharp }}:$ Notice that $a\parallel b$ whence $t=a\vee b\in \func{Re}%
(L),$ yet $t\notin U_{1^{\sharp }}.$

\item Let $c:=e.$ Since $U_{e}:=B_{2}^{\sharp }$ is \emph{not} a chain, it
follows by Corollary \ref{L-mod} that \emph{neither} $\mathfrak{I}(H_{\vee
}(B_{2}^{\sharp }))$ \emph{nor} $\mathfrak{I}(S_{\vee }(B_{2}^{\sharp }))$
is modular. We can double check this directly:\ Consider the ideals $%
A=\{e,a\},$ $B=\{e,b\}\ $and $C=\{e,a,t\}.$ Then $A\varsubsetneqq C,$ but $%
A+B=\{e,a,b,t\}$ and $B\cap C=\{e\}$ whence%
\begin{equation*}
(A+B)\cap C=C\neq A=A+(B\cap C).\blacksquare
\end{equation*}
\end{itemize}
\end{ex}

The following example shows that a\ bi-modular semiring is \emph{not
necessarily} modular.

\begin{ex}
\label{boolean-UT}Let $S=(U_{2}(\mathbb{B});+,\mathbf{0};\cdot ,I_{2})$ be
the eight-element semiring of upper triangular $2\times 2$ matrices over the
Boolean semiring $\mathbb{B}$. We show that $S$ is bi-modular but \emph{not}
modular (in fact, \emph{neither} left modular \emph{nor} right modular).

To keep the tables legible, write
\begin{eqnarray*}
e &=&%
\begin{pmatrix}
1 & 0 \\
0 & 0%
\end{pmatrix}%
,\quad f=%
\begin{pmatrix}
0 & 1 \\
0 & 0%
\end{pmatrix}%
,\quad g=%
\begin{pmatrix}
0 & 0 \\
0 & 1%
\end{pmatrix}%
, \\
p &:&=e+f,\quad q:=f+g,\quad I_{2}:=e+g,\quad r:=e+f+g.
\end{eqnarray*}%
The elements in the tables are ordered as $\mathbf{0},e,f,g,p,I_{2},q,r$.

\begin{minipage}[t]{0.46\textwidth}\centering
\small\par\smallskip
\begin{tabular}{c|cccccccc}
$+$&$\mathbf{0}$&$e$&$f$&$g$&$p$&$I_2$&$q$&$r$\\ \hline
$\mathbf{0}$&$\mathbf{0}$&$e$&$f$&$g$&$p$&$I_2$&$q$&$r$\\
$e$&$e$&$e$&$p$&$I_2$&$p$&$I_2$&$r$&$r$\\
$f$&$f$&$p$&$f$&$q$&$p$&$r$&$q$&$r$\\
$g$&$g$&$I_2$&$q$&$g$&$r$&$I_2$&$q$&$r$\\
$p$&$p$&$p$&$p$&$r$&$p$&$r$&$r$&$r$\\
$I_2$&$I_2$&$I_2$&$r$&$I_2$&$r$&$I_2$&$r$&$r$\\
$q$&$q$&$r$&$q$&$q$&$r$&$r$&$q$&$r$\\
$r$&$r$&$r$&$r$&$r$&$r$&$r$&$r$&$r$
\end{tabular}
\end{minipage}\hfill
\begin{minipage}[t]{0.46\textwidth}\centering
\small\par\smallskip
\begin{tabular}{c|cccccccc}
$\cdot$&$\mathbf{0}$&$e$&$f$&$g$&$p$&$I_2$&$q$&$r$\\ \hline
$\mathbf{0}$&$\mathbf{0}$&$\mathbf{0}$&$\mathbf{0}$&$\mathbf{0}$&$\mathbf{0}$&$\mathbf{0}$&$\mathbf{0}$&$\mathbf{0}$\\
$e$&$\mathbf{0}$&$e$&$f$&$\mathbf{0}$&$p$&$e$&$f$&$p$\\
$f$&$\mathbf{0}$&$\mathbf{0}$&$\mathbf{0}$&$f$&$\mathbf{0}$&$f$&$f$&$f$\\
$g$&$\mathbf{0}$&$\mathbf{0}$&$\mathbf{0}$&$g$&$\mathbf{0}$&$g$&$g$&$g$\\
$p$&$\mathbf{0}$&$e$&$f$&$f$&$p$&$p$&$f$&$p$\\
$I_2$&$\mathbf{0}$&$e$&$f$&$g$&$p$&$I_2$&$q$&$r$\\
$q$&$\mathbf{0}$&$\mathbf{0}$&$\mathbf{0}$&$q$&$\mathbf{0}$&$q$&$q$&$q$\\
$r$&$\mathbf{0}$&$e$&$f$&$q$&$p$&$r$&$q$&$r$
\end{tabular}
\end{minipage}

Notice that $S$ is non-commutative: $ef=f\neq \mathbf{0}=fe.$ Set
\begin{equation*}
O=\{\mathbf{0}\},\ E=\{\mathbf{0},e\},\ F=\{\mathbf{0},f\},\ G=\{\mathbf{0}%
,g\},\ P=\{\mathbf{0},p\},\text{ }Q=\{\mathbf{0},q\};\
\end{equation*}%
\begin{equation*}
E_{P}=\{\mathbf{0},e,p\},\ F_{P}=\{\mathbf{0},f,p\},\ F_{Q}=\{\mathbf{0}%
,f,q\},\ G_{Q}=\{\mathbf{0},g,q\},
\end{equation*}%
\begin{equation*}
U=\{\mathbf{0},e,f,p\},\text{ }V=\{\mathbf{0},f,g,q\},\text{ }W_{\ell }=\{%
\mathbf{0},f,g,p,q,r\},\text{ }W_{r}=\{\mathbf{0},e,f,p,q,r\}.
\end{equation*}%
We derive the complete lists of left, right, and two-sided ideals from the
tables and get (as shown below):%
\begin{equation*}
\begin{aligned} \mathcal I_\ell(S)&=\{O,E,F,P,E_P,F_P,U,V,W_\ell,S\},\\
\mathcal I_r(S)&=\{O,F,G,Q,F_Q,G_Q,U,V,W_r,S\},\\ \mathcal
I_2(S)&=\{O,F,U,V,S\}. \end{aligned}
\end{equation*}%
Every element has a \emph{unique} representation $\alpha e+\beta f+\gamma g$
with $\alpha ,\beta ,\gamma \in \mathbb{B}$ and we write it as the triple $%
(\alpha ,\beta ,\gamma ).$ Addition is coordinatewise join, and
multiplication is%
\begin{equation}
(\alpha ,\beta ,\gamma )(\alpha ^{\prime },\beta ^{\prime },\gamma ^{\prime
})=(\alpha \alpha ^{\prime },\,\alpha \beta ^{\prime }+\beta \gamma ^{\prime
},\,\gamma \gamma ^{\prime }).  \label{UT}
\end{equation}%
Because every element is a Boolean sum of $e,f,g$ and multiplication
distributes over addition, it suffices to check stability under left
multiplication by $e,f,g$ for left ideals, and under right multiplication by
$e,f,g$ for right ideals. In particular, for $x=(\alpha ,\beta ,\gamma )$,
\begin{eqnarray*}
ex &=&(\alpha ,\beta ,0),\quad fx=(0,\gamma ,0),\quad gx=(0,0,\gamma ), \\
xe &=&(\alpha ,0,0),\quad xf=(0,\alpha ,0),\quad xg=(0,\beta ,\gamma ).
\end{eqnarray*}%
These formulas give an exhaustive case distinction.

\begin{itemize}
\item Let $I$ be a left ideal of $S.$ If $I$ contains no element with $%
\gamma =1$ then $I\subseteq \{\mathbf{0},e,f,p\};$ the closure under
addition leaves exactly
\begin{equation*}
O,E,F,P,E_{P},F_{P},U.
\end{equation*}%
If $I$ contains an element with $\gamma =1$, then $fx=f$ and $gx=g$ force $%
f,g\in I$, and hence $q=f+g\in I$. If $I$ contains no element with $\alpha
=1 $, then $I=V=\{0,f,g,q\}$. If $I$ contains an element with $\alpha =1$,
the possibilities are: $I_{2}\in I$, in which case $I=S$; $e\in I$, which
together with $g\in I$ forces $I_{2}=e+g\in I$ and again $I=S$; or $p$ or $r$
belongs to $I$, which forces exactly $W_{\ell }=\{0,f,g,p,q,r\}$ unless $%
I_{2}$ also belongs to $I$. Thus the left-ideal list is exhaustive.

\item Let $I$ be a right ideal of $S.$ If no element of $I$ has $\alpha =1$,
then $I\subseteq \{0,f,g,q\}$, and join-closure gives exactly $%
O,F,G,Q,F_{Q},G_{Q},V$. If some element of $I$ has $\alpha =1$, then $xe=e$
and $xf=f$ force $e,f,p\in I$. If $g\in I$ (or $I_{2}\in I$), then $%
I_{2}=e+g\in I$ and so $I=S$. If $q$ or $r$ belongs to $I$ but $g,I_{2}$ do
not, then right multiplication and join-closure give $W_{r}=\{0,e,f,p,q,r\}$%
. If no element with $\gamma =1$ occurs, then $I=U=\{0,e,f,p\}$. This yields
precisely the listed right ideals.

\item The two-sided ideals are the intersection of the left-ideal and
right-ideal lists, namely $O,F,U,V,S$.
\end{itemize}

Notice $\mathfrak{I}(S)$ has order relations
\begin{equation*}
O\varsubsetneqq F\varsubsetneqq U\varsubsetneqq S,\qquad O\varsubsetneqq
F\varsubsetneqq V\varsubsetneqq S,\qquad U\parallel V.
\end{equation*}%
$U\cap V=F$, and $U+V=S$ (because $e\in U$, $g\in V$, and $e+g=I_{2}$).
Hence this lattice is the ordinal sum of the two-element chain $O<F$ and the
four-element Boolean lattice $\{F,U,V,S\}$, so it is modular. Thus $S$ is
bi-modular.

On the other hand, $\mathfrak{I}_{l}(S)$ is nonmodular: $E\subseteq E_{P}$,
but
\begin{equation*}
E+(F\cap E_{P})=E+O=E,\qquad (E+F)\cap E_{P}=U\cap E_{P}=E_{P};
\end{equation*}%
and $\mathfrak{I}_{r}(S)$ is nonmodular: $F\subseteq F_{Q}$, but%
\begin{equation*}
F+(G\cap F_{Q})=F+O=F,\qquad (F+G)\cap F_{Q}=V\cap F_{Q}=F_{Q}.\blacksquare
\end{equation*}
\end{ex}

\section{$k$-Modular Semirings}

\bigskip

For any demiring $S,$ the class $\mathfrak{K}(S)$ is closed under binary
intersections, whence a \emph{meet semi-lattice} with top element $S$
(identified with the empty intersection) and $(\mathfrak{K}(S),\cap ,\vee
_{k})$ is a lattice. On the other hand, neither $\mathfrak{K}(S),$ nor $%
\mathfrak{K}_{l}(S)$ nor $\mathfrak{K}_{r}(S),$ is closed under addition in
general. However, an \emph{adjusted join} gives each of these three classes
a join-semilattice structure.

\bigskip

The following result follows from Lemmata \ref{sub-equiv} and \ref{arbit-sum}%
:

\begin{prop}
\label{k-complete}Let $(S,+,\cdot )\ $be a demiring.

\begin{enumerate}
\item The classes $(\mathfrak{K}(S),\vee _{k})$ (resp. $(\mathfrak{K}%
_{l}(S)),\vee _{k}),$ $(\mathfrak{K}_{r}(S),\vee _{k})$) are
join-semilattices, where%
\begin{equation}
I\vee _{k}J:=\overline{I+J}.  \label{adj-join}
\end{equation}

\item $(\mathfrak{K}(S),\cap ,\vee _{k})$ is a lattice, which is bounded as
a meet-semilattice with top $S.$

\item If $S$ is a $k$-left-meet (resp. $k$-right-meet)\ demiring, then $(%
\mathfrak{K}_{l}(S)),\cap ,\vee _{k})$ (resp. $(\mathfrak{K}_{r}(S),\cap
,\vee _{k})$) is a lattice which is bounded as a meet-semilattice with top $%
S.$

\item If $S$ is a completely $k$-bi-meet (resp. completely $k$-left-meet,
completely $k$-right-meet)\ demiring, then $(\mathfrak{K}(S),\cap ,\vee
_{k}) $ (resp. $(\mathfrak{K}_{l}(S)),\cap ,\vee _{k}),$ $(\mathfrak{K}%
_{r}(S),\cap ,\vee _{k})$) is a bounded lattice with bottom $%
\dbigcap\limits_{I\in \mathfrak{K}(S)}I$ (resp. $\dbigcap\limits_{I\in
\mathfrak{K}_{l}(S)}I,$ $\dbigcap\limits_{I\in \mathfrak{K}_{r}(S)}I$)
identified with the \emph{empty sum} and top $S$ identified with the \emph{%
empty intersection}.
\end{enumerate}
\end{prop}

The following example shows that, even a commutative demiring, $S$ may \emph{%
fail} to be completely $k$-meet and that its bounded meet-semilattice $(%
\mathfrak{K}(S),\cap ,S)$ may have no bottom element.

\begin{ex}
\label{K(S)-not-compl}Let $\mathbb{N}_{+}^{\times }=(\mathbb{N},+;\times
,1), $ be the unital subdemiring of $\mathbb{W}_{+}^{\times }$ of positive
integers. For each $n\geq 1,$ consider the subtractive ideal $I_{n}:=n!%
\mathbb{N}.$ Notice that $I_{1}\supseteq I_{2}\supseteq \cdots $ and $%
\bigcap_{n=1}^{\infty }I_{n}=\varnothing .$ No $k$-ideal can be a lower
bound for this family: if $K$ is such a lower bound, pick $x\in K$ and
notice that for any $n>x$ we have $x\notin n!\mathbb{N}$. So, the
meet-semilattice $(\mathfrak{K}(\mathbb{N}_{+}^{\times }),\cap )$ is \emph{%
not} complete and has no bottom. Notice that $\mathbb{N}_{+}^{\times }$ is
\emph{not} a completely $k$-meet demiring.$\blacksquare $
\end{ex}

\bigskip

The following is an example of a completely $k$-left-meet demiring which is
not a complete left-meet demiring.

\bigskip

\begin{ex}
\label{KLS-not-compl}Consider the set $\mathbb{W}$ of whole numbers with the
usual ordering and define%
\begin{equation}
\phi :\mathbb{W}\longrightarrow \mathbb{W},\quad n\longmapsto 2\left\lfloor
\frac{n}{2}\right\rfloor ,  \label{phi}
\end{equation}%
which is the map that sends each non-negative integer to \emph{the greatest
even integer not exceeding it}. Then $\phi $ preserves maxima and $\phi
^{2}=\phi .$ It follows by Lemma \ref{phi(L)} that $S_{\max }^{\phi }=(%
\mathbb{W},\max ,\cdot _{\phi })$ is a demiring, where%
\begin{equation*}
m\cdot _{\phi }n:=\max \{\phi (m),n\}\text{ for all }m,n\in \mathbb{W}.
\end{equation*}%
Notice that $S_{\max }^{\phi }$ is \emph{noncommutative} because
\begin{equation*}
1\cdot _{\phi }0=\max \{\phi (1),0\}=0,\qquad 0\cdot 1=\max \{\phi (0),1\}=1.
\end{equation*}%
Moreover, $S_{\max }^{\phi }$ is \emph{not} a right hemiring, whence $\{0\}$
is not a left ideal: $2\cdot _{\phi }0=\max \{\phi (2),0\}=2\neq 0.$

\textbf{Claim I:}\ $S_{\max }^{\phi }$ is a left-meet demiring.

Given two left ideals $I$ and $J,$ pick any $a\in I$ and $b\in J$ and choose
an \emph{even} integer $e\geq \max \{a,b\}.$ Then%
\begin{eqnarray*}
e\cdot _{\phi }a &=&\max \{\phi (e),a\}=\max \{e,a\}=e, \\
e\cdot _{\phi }b &=&\max \{\phi (e),b\}=\max \{e,b\}=e,
\end{eqnarray*}%
i.e. $e\in I\cap J$ (which contains in fact all \emph{sufficiently large even%
} integers). So, $S_{\max }^{\phi }$ is a left-meet demiring.

\textbf{Claim II:}\ $S_{\max }^{\phi }$ is a \emph{not} a completely
left-meet demiring.

For each $k\in \mathbb{W}$, define%
\begin{equation*}
E_{k}:=\{2m\text{ }\mid \text{ }m\in \mathbb{W},\ m\geq k\}.
\end{equation*}%
Each $E_{k}$ is a left ideal: it is closed under maxima (the addition), and
for $e=2m\in E_{k}$ and any $s\in \mathbb{W}$, we have $s\cdot _{\phi
}e=\max \{\phi (s),e\}=2n\geq 2m$ with $n\geq m\geq k,$ whence $s\cdot
_{\phi }e\in E_{k}.$ Since $\bigcap\limits_{k\in \mathbb{W}%
}E_{k}=\varnothing ,$ we conclude that $S_{\max }^{\phi }$ is \emph{not} a
completely left-meet demiring.

\textbf{Claim III:}\ $(\mathfrak{K}_{l}(S_{\max }^{\phi }),\cap )=(\{\mathbb{%
W}\},\cap \},$ whence a complete lattice.

Let $I$ be any subtractive left ideal of $S_{\max }^{\phi }.$ Let $s\in
\mathbb{W}.$ Since any ideal of $S_{\max }^{\phi }$ contains all
sufficiently large even integers, choose an \emph{even} integer $e\geq s$
with $e\in I.$ Then $s+e=\max \{s,e\}=e\in I,$ whence $s\in I$ (since $I$ is
subtractive). So, $I=\mathbb{W}.\blacksquare $
\end{ex}

The lattice of $k$-ideals of a commutative semiring is not necessarily
modular. A machinery of producing \emph{counter examples} of the wrong claim
about the modularity of this lattice was given in our recent manuscript \cite%
{Abu2026}.

The original wrong claim about the modularity of $\mathfrak{K}(S),$ for any
commutative semiring $S,$ was announced (with no proof)\ by Henriksen in the
very same note \cite{Hen1958} in which he introduced the very important
class of subtractive ideals. This claim was repeated in several
papers/preprints (e.g. \cite{GD2024}, \cite{Gos2023}, \cite{SGBS}).

\bigskip

\begin{prop}
\label{semiring-join}(\cite{Abu2026})\ Let $(L,\vee )$ be a bounded
join-semilattice and consider its lattice of \emph{order ideals}%
\begin{equation*}
\func{Idl}(L)=\{\varnothing \neq J\subseteq \text{ }L\text{ }\mid \text{ }%
a\vee b\in J\Longleftrightarrow a,b\in J\}.
\end{equation*}

\begin{enumerate}
\item Fix $c\in L.$ We have an isomorphism of lattices
\begin{equation*}
\mathfrak{K}(D_{\vee }^{c}(L))\cong \func{Idl}(U_{c}),\quad
U_{c}:=[c\uparrow ):=\{x\in L\mid c\leq x\}.
\end{equation*}%
So, $\mathfrak{K}(D_{\vee }^{c}(L))$ is a modular (distributive) lattice if
and only if $U_{c}$ is a modular (distributive) join-semilattice.

\item Moreover, we have an isomorphism of lattices $\mathfrak{K}(H_{\vee
}(L))\cong \func{Idl}(L),$ whence $\mathfrak{K}(H_{\vee }(L))$ is a modular
(distributive) lattice if and only if $L$ is a modular (distributive)
join-semilattice.

\item Let $(L,\vee ,0)$ be bounded with a join-irreducible top $1\neq 0$. We
have an isomorphism of lattices $\mathfrak{K}(S_{\vee }(L))\cong \func{Idl}%
(L),$ and $\mathfrak{K}(S_{\vee }(L))$ is a modular (distributive)\ lattice
if and only if $L$ is a modular (distributive)\ semilattice.
\end{enumerate}
\end{prop}

\begin{ex}
Consider $B_{2}^{\sharp }$ from Example \ref{Re(L)}, \emph{neither} the
hemiring $H_{\vee }(B_{2}^{\sharp })$ \emph{nor} the semiring $S_{\vee
}(B_{2}^{\sharp })$ is modular. However, we have
\begin{equation*}
\mathfrak{K}(H_{\vee }(B_{2}^{\sharp }))=\mathfrak{K}(S_{\vee
}(B_{2}^{\sharp }))\cong B_{2}^{\sharp },
\end{equation*}%
since both lattices are give by
\begin{equation*}
\{\{e\},\{e,a\},\{e,b\},\{e,a,b,t\},B_{2}^{\sharp }\},
\end{equation*}%
whence distributive by Lemma \ref{mod-dist}. So, $H_{\vee }(B_{2}^{\sharp })$
and $S_{\vee }(B_{2}^{\sharp })$ are $k$\emph{-distributive} but neither of
them is modular.$\blacksquare $
\end{ex}

The following example was given in \cite{Abu2026} to show that $\mathfrak{K}%
(S)$ is \emph{nonmodular} in general even for commutative additively
idempotent semirings.

\begin{ex}
\label{N5+1}Let $(L,\vee ,0)$ be any bounded \emph{nonmodular}
join-semilattice (e.g. $L=N_{5},$ the \emph{smallest} nonmodular lattice).
Adjoin $1^{\sharp }\notin L$ and declare $x<1^{\sharp }$ for every $x\in L.$
Then $1^{\sharp }\neq 0$ is a join-irreducible top of the nonmodular
join-semilattice $L^{\sharp }:=L\sqcup \{1^{\sharp }\}$. The lattice $%
\mathfrak{K}(S_{\vee }(L^{\sharp }))\cong \func{Idl}(L^{\sharp })$ is
nonmodular by Proposition \ref{semiring-join}, i.e. the commutative
additively idempotent semiring $S_{\vee }(L^{\sharp })$ is \emph{not} $k$%
\emph{-modular}.$\blacksquare $
\end{ex}

\subsection*{Kuratowski and Nucleus Semirings}

\begin{punto}
Let $(\mathcal{P},\leq )\ $be a poset. A map $\mathfrak{c}:\mathcal{P}%
\longrightarrow \mathcal{P}$ is a \textbf{closure operator} (cf. \cite[7.1]%
{DP2002}) iff for all $x,y\in \mathcal{P}$, the following conditions hold:

\textbf{(CL1): }\emph{Extensivity}: $x\leq \mathfrak{c}(x);$

\textbf{(CL2): }\emph{Monotonicity}: $x\leq y\Longrightarrow \mathfrak{c}%
(x)\leq \mathfrak{c}(y);$

\textbf{(CL3):} \emph{Idempotence}: $\mathfrak{c}(\mathfrak{c}(x))=\mathfrak{%
c}(x).$

If $(L,\vee )$ is a join-semilattice, then we call a\emph{\ closure operator}
$\mathfrak{k}:L\longrightarrow L$ a \textbf{Kuratowski map} (cf. \cite[p. 198%
]{Ski1964}) iff

\textbf{(K):} $\mathfrak{k}(x\vee y)=\mathfrak{k}(x)\vee \mathfrak{k}(y)$
for all $x,y\in L.$

If $(L,\wedge )$ is a meet-semilattice, then we call a \emph{closure operator%
} $\mathfrak{n}:L\longrightarrow L$ a \textbf{nucleus map} (cf. \cite{PP2012}%
)\ iff

\textbf{(N):} $\mathfrak{n}(x\wedge y)=\mathfrak{n}(x)\wedge \mathfrak{n}(y)$
for all $x,y\in L.$
\end{punto}

\begin{punto}
\label{clos-operator}$(S,+,\cdot )$ be a demiring. Denote by $\mathcal{P}%
_{+}(S)$ the collection of all subsets of $S$ \emph{closed under addition}.
It follows by Lemma \ref{sub-equiv} (1, 2, 3) that%
\begin{equation*}
\overline{(-)}:\mathcal{P}_{+}(S)\longrightarrow \mathcal{P}_{+}(S)
\end{equation*}%
is a closure operator. Moreover, $\overline{(-)}$ restricts to closure
operators%
\begin{equation*}
\overline{(-)}:\mathfrak{I}(S)\longrightarrow \mathfrak{I}(S),\text{ }%
\overline{(-)}:\mathfrak{I}_{l}(S)\longrightarrow \mathfrak{I}_{l}(S),\text{
}\overline{(-)}:\mathfrak{I}_{r}(S)\longrightarrow \mathfrak{I}_{r}(S).
\end{equation*}
\end{punto}

Given a demiring/semiring $S$ and a (finite) collection $(I_{\lambda
})_{\Lambda }$ of ideals $I,J$ of $S,$ the obvious inclusions%
\begin{equation*}
\overline{\bigcap\limits_{\lambda \in \Lambda }I_{\lambda }}\overset{\text{%
Lemma \ref{sub-equiv}}}{\subseteq }\bigcap\limits_{\lambda \in \Lambda }%
\overline{I_{\lambda }}\text{ and }\sum\limits_{\lambda \in \Lambda }%
\overline{I_{\lambda }}\overset{\text{Lemma \ref{arbit-sum}}}{\subseteq }%
\overline{\sum\limits_{\lambda \in \Lambda }I_{\lambda }}
\end{equation*}%
might be strict (as Example \ref{noK-noN}\ below shows). This inspired the
following definitions (following \cite{Nas}):

\bigskip

\begin{punto}
We call a demiring $(S,+,\cdot ):$

\textbf{bi-Kuratowski }(resp. \textbf{left Kuratowski, right Kuratowski})
\textbf{demiring} iff $\overline{I+J}=\overline{I}+\overline{J}$ for any
two-sided (resp. left, right) ideals $I,J\subseteq S;$

\textbf{Kuratowski} \textbf{demiring} iff $S$ is left Kuratowski and right
Kuratowski;

\textbf{completely bi-Kuratowski (}resp. \textbf{completely left Kuratowski,
completely right Kuratowski) demiring }iff $\overline{\sum\limits_{\lambda
\in \Lambda }I_{\lambda }}=\sum\limits_{\lambda \in \Lambda }\overline{%
I_{\lambda }}$ for any \emph{nonempty} collection of two-sided (resp. left,
right) ideals $\{I_{\lambda }\}_{\Lambda };$

\textbf{completely Kuratowski demiring }iff $S$ is a left completely
Kuratowski right completely Kuratowski;

\textbf{bi-nucleus\ demiring }(resp. \textbf{left nucleus }(\textbf{right
nucleus})\textbf{\ }iff $\overline{I\cap J}=\overline{I}\cap \overline{J}$
for any two-sided (resp. left, right) ideals $I,J\subseteq S;$

\textbf{nucleus demiring }iff $S$ is left nucleus and right nucleus;

\textbf{completely bi-nucleus }(resp. \textbf{completely left nucleus,
completely right nucleus})\textbf{\ demiring }iff $\overline{%
\bigcap\limits_{\lambda \in \Lambda }I_{\lambda }}=\bigcap\limits_{\lambda
\in \Lambda }\overline{I_{\lambda }}$ for \emph{nonempty} collection of
ideals $\{I_{\lambda }\}_{\Lambda };$

\textbf{completely nucleus demiring }iff $S$ is completely left nucleus and
completely right nucleus.
\end{punto}

It follows immediately from the definitions that every bi-subtractive (resp.
left subtractive, right subtractive)\ demiring is bi-Kuratowski (resp. left
Kuratowski, right Kuratowski). The following example shows that the converse
is \emph{not} true even for commutative semirings.

\begin{ex}
\label{B(3,2)}Consider the commutative \emph{Alarc\'{o}n-Anderson semiring} $%
S=B(3,2)\cong \mathbb{W}/(2+1=2)$ introduced in \cite{AA1994-HJM}). One can
easily calculate%
\begin{equation*}
\mathfrak{I}(B(3,2))=\{\{0\},\{0,2\},S\}\text{ and }\mathfrak{K}%
(B(3,2))=\{\{0\},S\}.
\end{equation*}%
So, $B(3,2)$ is an austere semiring. One can see directly (or by applying
Proposition \ref{ex-bi-Kurat}) that $B(3,2)\ $is a Kuratowski semiring and a
nucleus semiring, but \emph{not} subtractive as $I=\{0,2\}$ is \emph{not}
subtractive ($\overline{I}=\{0,1,2\}\neq I$).$\blacksquare $
\end{ex}

\begin{ex}
If $S$ is a bi-subtractive (resp. left subtractive, right subtractive)
demiring, then $\overline{I}=I$ for every two-sided (resp. left, right)\
ideal, whence $S$ is \emph{trivially} completely bi-Kuratowski and
completely bi-nucleus (resp. completely left Kuratowski and completely left
nucleus, completely right Kuratowski and completely right nucleus).
\end{ex}

We exhibit first an example of a commutative semiring that is completely
Kuratowski and completely nucleus but \emph{not} subtractive.

\begin{ex}
\label{compN-not-Subt}Consider the commutative semirings $R:=B(3,2),$ $%
T:=([0,1];\max ,0;\min ,1)$ and $S:=R\times T.$ One can easily calculate%
\begin{equation*}
\mathfrak{I}(R)=\{\{0\},M,R\},\text{ }\mathfrak{K}(R)=\{\{0\},R\},\text{ }%
M:=\{0,2\},\text{ }\overline{M}=R.
\end{equation*}%
In particular, $R$ is \emph{not} subtractive. On the other hand, the ideals
of $T$ are precisely its \emph{nonempty} lower subsets and every such ideal
is subtractive, i.e. $T$ is subtractive. Since both of $R$ and $T$ are \emph{%
unital} (as all our semirings), we have $\mathfrak{I}(S)=\mathfrak{I}%
(R)\times \mathfrak{I}(T).$ On can easily see that%
\begin{equation*}
\overline{A\times D}=\overline{A}\times \overline{D}\text{ for every }A\in
\mathfrak{I}(R)\text{ and }D\in \mathfrak{I}(T),
\end{equation*}%
whence $\mathfrak{K}(S)=\mathfrak{K}(R)\times \mathfrak{K}(T)$ and $S$ is
\emph{not} subtractive (since $\overline{M\times T}=R\times T\neq M\times T$%
).

By Example \ref{B(3,2)}, the\emph{\ }semiring $R$ is Kuratowski and nucleus
whence completely Kuratowski and completely nucleus since $\mathfrak{I}(R)$
is \emph{finite}. On the other hand, $T$ is subtractive whence \emph{%
trivially} completely Kuratowski and completely nucleus.

Let $\{I_{\lambda }\}_{\lambda \in \Lambda }$ be an arbitrary \emph{nonempty}
collection of ideals. Then there exist two collections of ideals $%
\{A_{\lambda }\}_{\lambda \in \Lambda }\subseteq \mathfrak{I}(R)$ and $%
\{D_{\lambda }\}_{\lambda \in \Lambda }\subseteq \mathfrak{I}(T)$ such that $%
I_{\lambda }=A_{\lambda }\times D_{\lambda }$ for every $\lambda \in \Lambda
.$ It follows that
\begin{equation*}
\begin{tabular}{lllll}
$\overline{\sum_{\lambda \in \Lambda }I_{\lambda }}$ & $=$ & $\overline{%
\sum_{\lambda \in \Lambda }(A_{\lambda }\times D_{\lambda })}$ & $=$ & $%
\overline{(\sum_{\lambda \in \Lambda }A_{\lambda })\times (\sum_{\lambda \in
\Lambda }D_{\lambda })}$ \\
& $=$ & $\overline{\sum_{\lambda \in \Lambda }A_{\lambda }}\times \overline{%
\sum_{\lambda \in \Lambda }D_{\lambda }}$ & $=$ & $\sum_{\lambda \in \Lambda
}\overline{A_{\lambda }}\times \sum_{\lambda \in \Lambda }\overline{%
D_{\lambda }}$ \\
& $=$ & $\sum_{\lambda \in \Lambda }\left( \overline{A_{\lambda }}\times
\overline{D_{\lambda }}\right) $ & $=$ & $\sum_{\lambda \in \Lambda }\left(
\overline{A_{\lambda }\times D_{\lambda }}\right) .$%
\end{tabular}%
\end{equation*}%
So, $S=R\times T$ is completely Kuratowski. On the other hand%
\begin{equation*}
\begin{tabular}{lllll}
$\overline{\bigcap_{\lambda \in \Lambda }I_{\lambda }}$ & $=$ & $\overline{%
\bigcap_{\lambda \in \Lambda }(A_{\lambda }\times D_{\lambda })}$ & $=$ & $%
\overline{\left( \bigcap_{\lambda \in \Lambda }A_{\lambda }\right) \times
(\bigcap_{\lambda \in \Lambda }D_{\lambda })}$ \\
& $=$ & $\overline{\bigcap_{\lambda \in \Lambda }A_{\lambda }}\times
\overline{\bigcap_{\lambda \in \Lambda }D_{\lambda }}$ & $=$ & $%
\bigcap_{\lambda \in \Lambda }\overline{A_{\lambda }}\times \bigcap_{\lambda
\in \Lambda }\overline{D_{\lambda }}$ \\
& $=$ & $\bigcap_{\lambda \in \Lambda }\left( \overline{A_{\lambda }}\times
\overline{D_{\lambda }}\right) $ & $=$ & $\bigcap_{\lambda \in \Lambda
}\left( \overline{A_{\lambda }\times D_{\lambda }}\right) .$%
\end{tabular}%
\end{equation*}%
So $S=R\times T$ is completely nucleus.$\blacksquare $
\end{ex}

\begin{prop}
\label{leftN-leftM}Every left (right)\ nucleus demiring is left-meet
(right-meet).
\end{prop}

\begin{Beweis}
Let $S$ be a left nucleus demiring. Suppose that two left ideals $I,J$ of $S$
were \emph{disjoint}. Applying the definition of a left nucleus demiring, we
obtain $\overline{I}\cap \overline{J}=\overline{I\cap J}=\overline{%
\varnothing }=\varnothing ,$ i.e. $\overline{I}$ and $\overline{J}$ are
disjoint.

Notice that the set sum $H:=\overline{I}+_{\mathrm{Set}}\overline{J}\neq
\varnothing $ is a left ideal of $S.$ The subtractivity of $\overline{I}$
implies $\overline{I}\cap H=\varnothing :$ if $a+b\in \overline{I}$ with $%
a\in \overline{I},$ $b\in \overline{J},$ then $b\in \overline{I}$, a
contradiction. In particular, $I\cap H=\varnothing .$ On the other hand, $%
\overline{I}\subseteq \overline{H}:$ Fix $a^{\prime }\in \overline{I}$ and $%
b^{\prime }\in \overline{J}$ and notice that for each $x\in \overline{I},$
both
\begin{equation*}
a^{\prime }+b^{\prime },\quad x+(a^{\prime }+b^{\prime })=(x+a^{\prime
})+b^{\prime }
\end{equation*}%
belong to $H.$

Applying the definition of a left nucleus demiring to the left ideals $I$
and $H,$ we obtain $\overline{I}=\overline{I}\cap \overline{H}=\overline{%
I\cap H}=\overline{\varnothing }=\varnothing ,$ a contradiction. So, $I\cap
J\neq \varnothing .$ Since $I$ and $J$ were arbitrary left ideals of $S$, we
conclude that $S$ is a left-meet demiring.$\blacksquare $
\end{Beweis}

Since every left (right) subtractive demiring is \emph{trivially} left
(right)\ nucleus, the following result is a direct consequence of
Proposition \ref{leftN-leftM}:

\begin{cor}
\label{Lsubt-Lmeet}Every left (right) subtractive demiring is left (right)\
meet.
\end{cor}

The following example shows that even a bi-subtractive (resp. left
subtractive, right subtractive)\ demiring may \emph{fail }to be completely
meet (resp. completely left-meet, completely right-meet). In particular,
Proposition \ref{leftN-leftM} cannot be extended to completely nucleus
(resp. completely left nucleus, completely right nucleus)\ demirings.

\begin{ex}
\label{Zmax-min}Consider the commutative demiring $\mathbb{Z}_{\max }^{\min
}=(\mathbb{Z},\max ,\min ).$ Indeed, $\mathbb{Z}_{\max }^{\min }$ is \emph{%
not} even a pre-hemiring. Notice that $\mathbb{Z}_{\max }^{\min }$ is a
\emph{subtractive} demiring
\begin{equation*}
\mathfrak{K}(\mathbb{Z}_{\max }^{\min })=\mathfrak{I}(\mathbb{Z}_{\max
}^{\min })=\{\mathbb{Z}\}\cup \{(\downarrow m]\mid m\in \mathbb{Z}\}
\end{equation*}%
and it is linearly ordered by inclusion. Let $I,$ $J$ be any two ideals of $%
S,$ say $I\subseteq J.$ Then $I+_{\text{set}}J\subseteq J+_{\text{set}%
}J\subseteq J.$ Conversely, let $b\in J.$ If $b\in I,$ then $b=\max
\{b,b\}\in I+_{\text{set}}J.$ If $b\notin I,$ then choose $a\in I$ with $a<b$
(which is possible since $I$ is a down-set). Then $b=\max \{a,b\}\in I+_{%
\text{set}}J.$ It follows that $b\in I+_{\text{set}}J.$ So, $I\subseteq
J=I+_{\text{set}}J,$ whence $I+J=I+_{\text{set}}J.$ It follows that $\mathbb{%
Z}_{\max }^{\min }$ is a join demiring. Since $\mathbb{Z}_{\max }^{\min }$
is subtractive, we conclude that $\mathbb{Z}_{\max }^{\min }$ is completely
Kuratowski and completely nucleus demiring. However, $\mathbb{Z}_{\max
}^{\min }$ is \emph{not} a completely meet demiring; for instance, $%
\bigcap\limits_{n\in \mathbb{W}}(\downarrow -n]=\varnothing .\blacksquare $
\end{ex}

\begin{rem}
\label{rem:join}Let $(S,+,\cdot )$ be a demiring. If $S$ is \emph{not} a
Kuratowski demiring, then adjusting the join so that $I\vee _{k}J:=I%
\overline{\vee }J:=\overline{I+J}$ as in (\ref{adj-join}) makes $(\mathfrak{K%
}(S),\vee _{k}),$ $(\mathfrak{K}_{l}(S),\vee _{k})$ and $(\mathfrak{K}%
_{r}(S),\vee _{k})$ join-semilattices. Moreover, it follows that Lemma \ref%
{sub-equiv} that $(\mathfrak{K}(S),\cap ,\vee _{k})$ is a lattice. If $S$ is
$k$-left-meet ($k$-right-meet), then $(\mathfrak{K}_{l}(S),\cap ,\vee _{k})$
($(\mathfrak{K}_{r}(S),\cap ,\vee _{k})$) a join-semilattice.$\blacksquare $
\end{rem}

\begin{defn}
We say that a demiring $(S,+,\cdot )$ is

\begin{enumerate}
\item $k$\textbf{-bi-modular} (resp. \textbf{left }$k$\textbf{-modular},
\textbf{right }$k$\textbf{-modular}) iff $(\mathfrak{K}(S),\vee _{k})$
(resp. $\mathfrak{K}_{l}(S),\vee _{k}),$ $(\mathfrak{K}_{r}(S),\vee _{k})$)
is a modular join-semilattice.

\item $k$\textbf{-modular} iff $S$ is left $k$-modular and right $k$-modular.

\item $k$\textbf{-bi-distributive} (resp. \textbf{left }$k$\textbf{%
-distributive}, \textbf{right }$k$\textbf{-distributive}) iff $(\mathfrak{K}%
(S),\vee _{k})$ (resp. $\mathfrak{K}_{l}(S),\vee _{k}),$ $(\mathfrak{K}%
_{r}(S),\vee _{k})$) is a distributive join-semilattice.

\item $k$\textbf{-distributive} iff $S$ is left $k$-distributive and right $%
k $-distributive.
\end{enumerate}
\end{defn}

The following theorem gives a simple characterization of the Kuratowski
demirings, namely as those for which \emph{the class of subtractive ideals
is closed under addition.}

\begin{punto}
Let $(S,+,\cdot )\ $be a demiring. We say that a subtractive two-sided
(resp. left, right)\ ideal $I$ of $S$ is \textbf{subtractively finitely
generated} (or $k$\emph{-finitely generated}) iff $I=\overline{K},$ for some
finitely generated two-sided (resp. left, right)\ ideal $K=<a_{1},\cdots
,a_{n}>.$
\end{punto}

The following example shows that a $k$-finitely generated ideal is not
necessarily finitely generated.

\begin{thm}
\label{kurat-equiv}The following are equivalent for a demiring $(S,+,\cdot
): $

\begin{enumerate}
\item $S$ is a bi-Kuratowski (resp. left Kuratowski, right Kuratowski)\
demiring;

\item $S$ is a completely bi-Kuratowski (resp. completely left Kuratowski,
completely right Kuratowski)\ demiring;

\item For every \emph{nonempty} collection $(K_{\lambda })_{\lambda \in
\Lambda }$ of subtractive two-sided (resp. left, right)\ ideals of $S$, the
two-sided (resp. left, right)\ ideal $\sum\limits_{\lambda \in \Lambda
}K_{\lambda }$ is subtractive.

\item $\mathfrak{K}(S)$ (resp. $\mathfrak{K}_{l}(S),$ $\mathfrak{K}_{r}(S)$%
)\ is closed under addition.

\item $I+J$ is subtractive for any pair $\{I,J\}$ of $k$-finitely generated
subtractive two-sided (resp. left, right)\ ideals;

\item $\overline{A+B}=\overline{A}+\overline{B}$ for any pair $\{A,B\}$ of
finitely generated two-sided (resp. left, right) ideals;

\item $\overline{<s>+<t>}=\overline{<s>}+\overline{<t>}$ for any $s,t\in S.$
\end{enumerate}
\end{thm}

\begin{Beweis}
We prove the result only for the two-sided version as the proof of the
one-sided version is similar.

\smallskip \noindent $(1\Longrightarrow 2)$ Assume that $S$ is
bi-Kuratowski. Induction on $n$ gives $\overline{I_{1}+\cdots +I_{n}}=%
\overline{I_{1}}+\cdots +\overline{I_{n}}$ for every nonempty finite family
of ideals $I_{1},\cdots ,I_{n}.$

Let $(I_{\lambda })_{\lambda \in \Lambda }$ be a \emph{nonempty} family of
ideals of $S,$ and let $\mathcal{F}$ be the set of finite \emph{nonempty}
subsets of $\Lambda $. For $F\in \mathcal{F}$, set $D_{F}=\sum_{\lambda \in
F}I_{\lambda }.$ If $F,G\in \mathcal{F}$, then $D_{F},$ $D_{G}\subseteq
D_{F\cup G},$ whence $(D_{F})_{F\in \mathcal{F}}$ is a directed family of
ideals and $\sum_{\lambda \in \Lambda }I_{\lambda }=\bigcup_{F\in \mathcal{F}%
}D_{F}.$ The subtractive closure commutes with directed unions by Lemma \ref%
{arbit-sum} (3) and so%
\begin{equation*}
\overline{\sum_{\lambda \in \Lambda }I_{\lambda }}=\overline{\bigcup_{F\in
\mathcal{F}}D_{F}}=\bigcup_{F\in \mathcal{F}}\overline{D_{F}}=\bigcup_{F\in
\mathcal{F}}\sum_{\lambda \in F}\overline{I_{\lambda }}=\sum_{\lambda \in
\Lambda }\overline{I_{\lambda }}.
\end{equation*}

\smallskip \noindent \smallskip \noindent $(2\Longrightarrow 3)$ Let $%
(K_{\lambda })_{\lambda \in \Lambda }$ be a nonempty (possibly infinite)
family of subtractive ideals of $S.$ Then $\overline{K_{\lambda }}%
=K_{\lambda }$ and condition and it follows by (2) that $\overline{%
\sum_{\lambda \in \Lambda }K_{\lambda }}=\sum_{\lambda \in \Lambda }%
\overline{K_{\lambda }}=\sum_{\lambda \in \Lambda }K_{\lambda },$ i.e. $%
\sum_{\lambda \in \Lambda }K_{\lambda }$ is subtractive.

\smallskip \noindent $(3\Longrightarrow 4\Longrightarrow 5)$ Obvious.

\smallskip \noindent $(5\Longrightarrow 6)$ Applying (5)\ to $I:=\overline{A}
$ and $J:=\overline{B},$ we know that $\overline{A}+\overline{B}=I+J$ is
subtractive, i.e.%
\begin{equation*}
\overline{A}+\overline{B}=\overline{\overline{A}+\overline{B}}\overset{\text{%
Lemma \ref{arbit-sum} (2)}}{=}\overline{A+B}.
\end{equation*}

$(6\Longrightarrow 7)\ $Obvious.

\smallskip \noindent $(7\Longrightarrow 1)$ Let $I,$ $J$ be arbitrary ideals
of $S.$

\textbf{Claim:\ }$\overline{<w>}\subseteq \overline{I}+\overline{J}$ for any
$w\in I+J.$

If $w\in I$ ($w\in J$), then $\overline{<w>}\subseteq \overline{I}\subseteq
\overline{I}+\overline{J}$ ($\overline{<w>}\subseteq \overline{J}\subseteq
\overline{I}+\overline{J}$).

If $w=g+h$ for some $g\in I$ and $h\in J,$ then $<w>\subseteq <g>+<h>,$
whence $\overline{<w>}\subseteq \overline{<g>+<h>}=\overline{<g>}+\overline{%
<h>}\subseteq \overline{I}+\overline{J}.$

Notice that (by our definition of the sum of ideals), $I,J\subseteq I+J$
whence $\overline{I},$ $\overline{J}\subseteq \overline{I+J}$ and so $%
\overline{I}+\overline{J}\subseteq \overline{I+J}.$ For the reverse
inclusion, let $x\in \overline{I+J}.$ Then there exist $u,v\in I+J$ such
that $x+u=v.$ So, $x\in \overline{<u>+<v>}=\overline{<u>}+\overline{<v>}%
\subseteq \overline{I}+\overline{J}.$ We conclude that $\overline{I+J}=%
\overline{I}+\overline{J}$ for all ideals $I,J$ of $S.\blacksquare $
\end{Beweis}

\begin{rem}
Let $(S,+,\cdot )\ $be a demiring and $I$ a subtractive ideal of $S.$ It's
\emph{not} true, in general, that every element of $I$ belongs to a finitely
generated subtractive ideal contained in $I.$ For a counterexample see
Example \ref{wK-not-K}. Moreover, a $k$-finitely generated ideal of a
demiring need not be finitely generated. For instance, for $x=(\alpha ,\beta
)$ in Example \ref{wK-not-K}, the subtractive infinite ideal $\overline{<x>}=%
\overline{\{\mathbf{0},x\}}=(\downarrow x]$ is $k$-finitely generated but
\emph{not} finitely generated (every finitely generated \emph{proper} ideal
is finite).
\end{rem}

The assumption that the subtractive ideals $I,J$ in Theorem \ref{kurat-equiv}
(5)\ are $k$\emph{-finitely generated} cannot be replaced by the assumption
that $I$ and $J$ are finitely generated as Example \ref{wK-not-K} below
shows. This inspires introducing a new class of demirings.

\begin{defn}
We call a demiring $(S,+,\cdot ):$

\textbf{weakly bi-Kuratowski} (resp. \textbf{weakly left Kuratowski},
\textbf{weakly right Kuratowski}) demiring iff the class $\mathfrak{K}%
_{f.g.}(S)$ of finitely generated subtractive two-sided (resp. left, right)\
ideals is closed under addition;

\textbf{weakly Kuratowski demiring} iff $S$ is weakly left Kuratowski and
weakly right Kuratowski.
\end{defn}

In what follows we provide an example of a commutative weakly Kuratowski
semiring which is \emph{neither} a Kuratowski semiring \emph{nor} $k$%
-modular.

\begin{ex}
\label{wK-not-K}Consider the pentagon lattice
\begin{equation*}
N_{5}=\{e,a,b,c,t\},\qquad e\prec a\prec c\prec t,\qquad e\prec b\prec
t,\qquad b\parallel a,c.
\end{equation*}%
Let $(0,1)\subseteq \mathbb{R}$ be the open interval of real numbers and set
\begin{equation*}
\mathbf{0}:=(e,0),\qquad T:=\{\mathbf{0}\}\cup (N_{5}\times (0,1)).
\end{equation*}%
Equip $T$ with the coordinatewise order, declaring $\mathbf{0}$ to be the
least element. Thus
\begin{equation*}
(m,s)\leq (n,u)\quad \Longleftrightarrow \quad m\leq n\text{ in }N_{5}\text{
and }s\leq u.
\end{equation*}%
The join operation is given by
\begin{equation*}
(m,s)\vee _{T}(n,u)=(m\vee n,\max \{s,u\}).
\end{equation*}%
Adjoin a new element $1^{\sharp }\notin T$ and declare $x<1^{\sharp }$ for
all $x\in T.$ Then $1^{\sharp }$ is a join-irreducible greatest element of
the bounded join-semilattice $T^{\sharp }=T\sqcup \{1^{\sharp }\}.$ Consider
the associated commutative additively idempotent semiring $S_{\vee
}(T^{\sharp })=(T^{\sharp };\vee ,\mathbf{0};\cdot _{\vee },1^{\sharp }).$

\medskip \noindent \textbf{Claim I: }$\mathfrak{K}_{f.g.}(S_{\vee
}(T^{\sharp }))=\{\{\mathbf{0}\},S_{\vee }(T^{\sharp })\}.$

Let $K=\langle x_{1},\cdots ,x_{n}\rangle $ be a finitely generated ideal of
$S_{\vee }(T^{\sharp }).$ If $1^{\sharp }\in K$, then $K=S_{\vee }(T^{\sharp
})$, since $1^{\sharp }$ is the multiplicative identity. Suppose that $%
1^{\sharp }\notin K$. Then $x_{i}\in T$ for $i=1,\ldots ,n$. By the
definition of multiplication, we have
\begin{equation*}
K=\{0\}\cup \left\{ \bigvee_{i\in F}x_{i}\ |\ \varnothing \neq F\subseteq
\{1,\cdots ,n\}\right\} .
\end{equation*}%
Indeed, multiplication of any generator by an element of $S_{\vee
}(T^{\sharp })$ gives either that generator or $\mathbf{0}$, and addition is
idempotent. Consequently, $\left\vert K\right\vert \leq 2^{n}.$ In
particular, $K$ is finite. Now, suppose that $K$ is subtractive and $K\neq \{%
\mathbf{0}\}$. Since $1^{\sharp }\notin K$, there exist $m\in N_{5}$ and $%
\beta \in (0,1)$ such that $(m,\beta )\in K.$ For every real number $\alpha $
satisfying $0<\alpha <\beta $, we have $(e,\alpha )+(m,\beta )=(m,\beta )\in
K.$ The subtractivity of $K$ therefore implies that $(e,\alpha )\in K$ for
every $0<\alpha <\beta .$ This contradicts the finiteness of $K$, since
there are infinitely many such real numbers $\alpha $. Thus, every finitely
generated subtractive ideal is either $\{\mathbf{0}\}$ or $S_{\vee
}(T^{\sharp }),$ i.e. $\mathfrak{K}_{f.g.}(S_{\vee }(T^{\sharp }))=\{\{%
\mathbf{0}\},S_{\vee }(T^{\sharp })\}.$ It follows immediately that $%
\mathfrak{K}_{f.g.}(S_{\vee }(T^{\sharp }))$ is closed under addition, i.e. $%
S_{\vee }(T^{\sharp })$ is weakly Kuratowski.

\medskip \noindent \textbf{Claim II: }$S_{\vee }(T^{\sharp })$\textbf{\ }is
\emph{not} a Kuratowski semiring.

Choose real numbers $0<\alpha <\beta <1$ and set%
\begin{equation*}
x:=(a,\beta ),\qquad y:=(b,\beta ),\qquad z:=(c,\alpha ),\qquad w:=(t,\beta
).
\end{equation*}%
Consider the principal order ideals of $T^{\sharp }:$ $I:=(\downarrow x]$
and $J:=(\downarrow y].$ These are subtractive ideals of $S_{\vee
}(T^{\sharp })$. Indeed, they are join-closed and downward closed, contain $%
\mathbf{0}$, and are stable under multiplication by every element of $%
S_{\vee }(T^{\sharp })$. Notice that $w=(t,\beta )=(a\vee b,\beta )=x+y\in
I+J.$ We claim that $z\notin I+J$. Indeed, if $z=u+v$ for some $u\in I$ and $%
v\in J$, then the first coordinate of $u$ must belong to $\{e,a\}$, while
the first coordinate of $v$ must belong to $\{e,b\}$. However, the join of
an element of $\{e,a\}$ and an element of $\{e,b\}$ belongs to $\{e,a,b,t\},$
and can therefore never equal $c,$ a contradiction. Consequently, $z\notin
I+J.$ On the other hand,
\begin{equation*}
z+w=(c\vee t,\max \{\alpha ,\beta \})=(t,\beta )=w\in I+J.
\end{equation*}%
Thus
\begin{equation*}
w\in I+J,\qquad z+w\in I+J,\qquad z\notin I+J.
\end{equation*}%
It follows that $I+J$ is \emph{not} subtractive. Hence $S_{\vee }(T^{\sharp
})$ is not a Kuratowski semiring.

\noindent \textbf{Claim III: }$S_{\vee }(T^{\sharp })$ is \emph{not} $k$%
-modular.

First of all notice that join-semilattice $T^{\sharp }$ is in fact a bounded
lattice with
\begin{equation*}
(m,s)\wedge (n,u)=(m\wedge n,\min (s,u))
\end{equation*}%
with bottom $\mathbf{0}$ and top $1^{\sharp }.$

Fix $\beta \in (0,1)$ and write
\begin{equation*}
e_{\beta }=(e,\beta ),\quad a_{\beta }=(a,\beta ),\quad b_{\beta }=(b,\beta
),\quad c_{\beta }=(c,\beta ),\quad t_{\beta }=(t,\beta ).
\end{equation*}%
The five elements
\begin{equation*}
\{e_{\beta },a_{\beta },b_{\beta },c_{\beta },t_{\beta }\}
\end{equation*}%
form a sublattice of $T^{\sharp }$ isomorphic to $N_{5},$ whence $T^{\sharp
} $ is not modular by Lemma \ref{mod-dist}. It follows by Proposition \ref%
{semiring-join} (3) that $\mathfrak{K}(S_{\vee }(T^{\sharp })\cong \func{Idl}%
(T^{\sharp })$ is non-modular.$\blacksquare $
\end{ex}

\begin{theorem}
\label{nucleus-equiv}Let $(S,+,\cdot )$ be a demiring. The following are
equivalent:

\begin{enumerate}
\item $S$ is a bi-nucleus (resp. left nucleus, right nucleus)\ demiring;

\item $\overline{I\cap J}=\overline{I}\cap \overline{J}$ for every pair of
finitely generated two-sided (left, right) ideals $I,J$ of $S;$

\item $\overline{I\cap J}=\overline{I}\cap \overline{J}$ for every pair of
two-sided (left, right) ideals $I,J$ of $S$ generated by \emph{at most two}
elements.
\end{enumerate}
\end{theorem}

\begin{Beweis}
We prove only the two-sided version only as the proofs of the one-sided
versions are similar.

$(1\Longrightarrow 2\Longrightarrow 3)$ Obvious.

$(3\Longrightarrow 1)$ Let $I,J$ be arbitrary ideals of $S.$ Clearly, $%
\overline{I\cap J}\subseteq \overline{I}\cap \overline{J}.$ For the reverse
inclusion, let $x\in \overline{I}\cap \overline{J}.$ Then there exist $a\in
I $ and $b\in J$ such that $x+a\in I$ and $x+b\in J.$ Set $%
F:=(a,x+a)\subseteq I$ and $G=(b,x+b)\subseteq J.$ Then $F$ and $G$ are
finitely generated ideals. Furthermore, $a,$ $x+a\in F$ and $b,$ $x+b\in G$.
Notice that $x\in \overline{F}\cap \overline{G}=\overline{F\cap G}\subseteq
\overline{I\cap J}. $ We conclude that $\overline{I\cap J}=\overline{I}\cap
\overline{J}$ for all ideals $I,J$ of $S$. Thus $S$ is a bi-nucleus demiring.%
$\blacksquare $
\end{Beweis}

While a bi-Kuratowski (resp. left Kuratowski, right Kuratowski) demiring is
completely bi-Kuratowski (resp. completely left Kuratowski, completely right
Kuratowski) as shown in Theorem \ref{kurat-equiv}, the following example
provides a commutative nucleus semiring which is \emph{not} completely
nucleus.

\begin{ex}
\label{N-not-comN}Consider the commutative semiring $\mathbb{W}_{+}^{\times
} $ of whole numbers.

\textbf{Claim I:}\ $\mathbb{W}_{+}^{\times }$ is a nucleus semiring.

Any non-zero ideal of $\mathbb{W}_{+}^{\times }$ is unbounded, whence
\begin{equation*}
\overline{I}=d(I)W,\quad d(I):=\gcd (I\backslash \{0\}).
\end{equation*}%
(by Lemma \ref{sub-W-N}). Let $I,J$ be \emph{nonzero} ideals of $S.$ Set $%
d:=d(I)$ and $e:=d(J)$. Since $I$ contains all sufficiently large multiples
of $d$ and $J$ contains all sufficiently large multiples of $e,$ we conclude
that $I\cap J$ contains all sufficiently large multiples of $\func{lcm}(d,e)$%
. Moreover, every element of $I\cap J$ is divisible by both $d$ and $e$, and
hence by $\func{lcm}(d,e),$ i.e. $d(I\cap J)=\func{lcm}(d,e).$ It follows
that%
\begin{equation*}
\overline{I\cap J}=\func{lcm}(d,e)\mathbb{W}=d\mathbb{W}\cap e\mathbb{W}=%
\overline{I}\cap \overline{J}.
\end{equation*}%
Thus $S$ is a nucleus commutative semiring.

\textbf{Claim II:}\ $\mathbb{W}_{+}^{\times }$ is \emph{not} a nucleus
semiring.

For every $n\geq 1$, consider%
\begin{equation*}
I_{n}:=\{0\}\cup \{m\in \mathbb{W}\mid m\geq n\}.
\end{equation*}%
It is easy to see that $I_{n}$ is an ideal of that $\overline{I_{n}}=\mathbb{%
W}.$ On the other hand, the ideals $(I_{n})_{n\geq 1}$ are pairwise distinct
and $\bigcap_{n\geq 1}I_{n}=\{0\}.$ It follows that
\begin{equation*}
\overline{\bigcap_{n\in \mathbb{N}}I_{n}}=\overline{\{0\}}=\{0\}\neq \mathbb{%
W}=\bigcap_{n\in \mathbb{N}}\overline{I_{n}}.\blacksquare
\end{equation*}
\end{ex}

\begin{defn}
We call a demiring $(S,+,\cdot ):$

\textbf{bi-uniserial} (resp. \textbf{left uniserial}, \textbf{right uniserial%
}) iff $\mathfrak{I}(S)\ $(resp. $\mathfrak{I}_{l}(S),$ $\mathfrak{I}_{r}(S)$%
) is linearly ordered;

\textbf{uniserial} iff $S$ is left uniserial and right uniserial;

$k$-\textbf{bi-uniserial} (resp. \textbf{left }$k$-\textbf{uniserial},
\textbf{right }$k$-\textbf{uniserial}) iff $\mathfrak{K}(S)\ $(resp. $%
\mathfrak{K}_{l}(S),$ $\mathfrak{K}_{r}(S)$) is linearly ordered;

$k$\textbf{-uniserial} iff $S\ $is left $k$-uniserial and right $k$%
-uniserial.
\end{defn}

\begin{defn}
We call a demiring $(S,+,\cdot )$

\textbf{bi-austere} (resp. \textbf{left austere}, \textbf{right austere})
iff $S$ has no non-zero proper subtractive two-sided (resp. left, right)\
ideals.

\textbf{austere} iff $S$ is left and right austere;

$k$\textbf{-ideal-simple} (resp. left $k$-ideal-simple, right $k$%
-ideal-simple) iff $S$ has no \emph{proper} subtractive two-sided (resp.
left, right)\ ideal $I$ with $\left\vert I\right\vert \geq 2;$

$k$\textbf{-ideal-free} (resp. left $k$-ideal-free, right $k$-ideal-free)
iff $S$ is the only subtractive two-sided (resp. left, right)\ ideal of $S;$
\end{defn}

\begin{defn}
We call a demiring $(S;+,0;\cdot )$

\textbf{bi-uniform} (resp. \textbf{left uniform}, \textbf{right uniform})
iff $(I\cap J)\backslash \{0\}\neq \varnothing $ for any two-sided (resp.
left, right) ideals $I,J$ of $S$ with $I\backslash \{0\}\neq \varnothing $
and $J\backslash \{0\}\neq \varnothing .$

$k$-\textbf{bi-uniform} (resp. \textbf{left }$k$-\textbf{uniform}, \textbf{%
right }$k$-\textbf{uniform}) iff $(I\cap J)\backslash \{0\}\neq \varnothing $
for any two-sided (resp. left, right) $k$-ideals $I,J$ of $S$ with $%
I\backslash \{0\}\neq \varnothing $ and $J\backslash \{0\}\neq \varnothing .$

\textbf{uniform} (resp. $k$\textbf{-uniform}) iff $S$ is left uniform and
right uniform (resp. left $k$-uniform and right $k$-uniform).
\end{defn}

\begin{rem}
Let $(S,+,\cdot )$ be a demiring.

\begin{itemize}
\item $S$ is a pre-hemiring. In this case, every subtractive subset of $S$
contains $0_{S}$ and so:

$S$ is bi-austere (resp. left austere, right austere) if and only if $S$ is $%
k$-ideal-simple (resp. left $k$-ideal-simple, right $k$-ideal-simple).

\item $S$ is \emph{not} a pre-hemiring. In this case:

$S$ is bi-austere (resp. left austere, right austere) if and only if $S$ is $%
k$-ideal-free (resp. left $k$-ideal-free, right $k$-ideal-free).
\end{itemize}
\end{rem}

\begin{lem}
\label{uniform-monoid}Let $(M,+,0)$ be a commutative monoid with $\left\vert
M\right\vert \geq 2$ and denote with $\mathfrak{K}(M)$ the class of
subtractive submonoids of $M.$ If $\mathfrak{K}(M)=\{\{0\},M\},$ then $M$ is
uniform, i.e. the intersection of any two non-zero submonoids of $M$ is
non-zero.
\end{lem}

\begin{Beweis}
Fix $x\in M\backslash \{0\}.$

\begin{itemize}
\item $2x=0.$ In this case, $<x>=\{0,x\}.$

\item $2x\neq 0.$ In this case, $\overline{<2x>}=M$ and so there are $p,q\in
\mathbb{W}$ with $x+2px=2qx.$ The indices $2p+1$ and $2q$ are different, so
this is an eventual-periodicity relation for the sequence $nx$.
\end{itemize}

In either cases, the cyclic submonoid $<x>$ is finite. We consider now two
cases:

\textbf{Case I:}\ $nx=0$ for some $x\in M\backslash \{0\}$ and $n\in \mathbb{%
N}.$

Let $A:=<x>=\{0,x,\cdots ,(n-1)x\}.$ Every element of $A$ has a finite order
(dividing $n$), so $-y=(n-1)y\in A$ and $A\subseteq M$ is a subgroup.
Moreover, $A$ is subtractive: Let $m\in \overline{A},$ so that $m+a=%
\widetilde{a}$ for some $a,\widetilde{a}\in A.$ Since $A$ is a subgroup of $%
M,$ it follows that $m=\widetilde{a}-a\in A,$ whence $\overline{A}\subseteq
A.$ Since $\mathfrak{K}(M)=\{\{0\},M\},$ we conclude that $A=M.$ It follows
that $M=<x>$ is a finite group and every \emph{non-zero} submonoid of $M$
has finite-order elements whence a subgroup of $M$ and so a non-zero
subtractive submonoid of $M$ which is finally equal to $M$ (since $\mathfrak{%
K}(M)=\{\{0\},M\}$). It follows that $A\cap B=M\cap M=M\neq 0$ for any pair $%
\{A,B\}$ of \emph{non-zero} submonoids of $M.$

\textbf{Case II:\ }$nx\neq 0$ for all $x\in M\backslash \{0\}\ $and $n\in
\mathbb{N}$.

Let $x\in M\backslash \{0\}.$ An eventual period $d$ and an index $r$ with
periodicity thereafter imply the existence of a positive multiple $k$ of $d$
with $k\geq r$ such that $2kx=kx,$ whence $e_{x}=kx\neq 0$ is idempotent.

It follows that $\overline{\{0,e_{x}\}}=M.$ If $s+u=v$ with $u,v\in
\{0,e_{x}\}$, then either $s=0$, $s=e_{x}$, or $s+e_{x}=e_{x}$. The
remaining possibility $s+e_{x}=0$ is impossible, since it would give%
\begin{equation*}
e_{x}=e_{x}+0=e_{x}+(s+e_{x})=s+e_{x}=0.
\end{equation*}%
It follows that $s+e_{x}=e_{x}$ for every $s\in M$. Thus each $e_{x}$ is an
additive absorbing element. Since such an element is \emph{unique}, every
\emph{nonzero} submonoid of $M$ contains this same non-zero element $e_{M}.$%
\emph{\ }If $A,B$ are non-zero submonoids of $S,$ then $0\neq e_{M}\in A\cap
B.\blacksquare $
\end{Beweis}

\begin{prop}
\label{ex-bi-Kurat}Let $(S,+,\cdot )$ be a demiring.

\begin{enumerate}
\item If $S$ is $k$-bi-uniserial (resp. left $k$-uniserial, right $k$%
-uniserial), then $S$ is bi-Kuratowski (resp. left Kuratowski, right
Kuratowski).

\item If $S$ is a bi-uniserial (resp. left uniserial, right uniserial)
demiring, then $S$ is a bi-nucleus (resp. left nucleus, right nucleus)
demiring.

\item If $S$ is a bi-austere (resp. left austere, right austere) demiring,
then $S$ is a bi-Kuratowski (resp. left Kuratowski, right Kuratowski)
demiring.

\item If $S$ is a bi-austere demiring, then $S$ is bi-nucleus and bi-uniform.

\item Let $S$ be left\ (right) austere. Then $S$ is left (right) nucleus if
and only if $S$ is left-meet (right-meet) and left (right) uniform.
\end{enumerate}
\end{prop}

\begin{Beweis}
We prove the result only for the bi/two-sided version, as the proof for the
other versions is similar.

\begin{enumerate}
\item Let $S$ be a $k$-bi-uniserial demiring. Let $I,$ $J$ be any two ideals
of $S.$ Since $S$ is $k$-bi-uniserial, the $k$-ideals $\overline{I}$ and $%
\overline{J}$ are comparable, say $\overline{I}\subseteq \overline{J}.$ It
follows by Lemma \ref{sub-equiv} that $I+J\subseteq \overline{I}+\overline{J}%
=\overline{J}$ whence $\overline{I+J}\subseteq \overline{\overline{J}}=%
\overline{J}$ (by Lemma \ref{sub-equiv} (2)). On the other hand, $J\subseteq
I+J$ implies $\overline{J}\subseteq \overline{I+J}.$ So, we have $\overline{%
I+J}=\overline{J}=\overline{I}+\overline{J}.$

\item Let $S$ be a bi-uniserial demiring. Let $I,$ $J$ be any two ideals of $%
S,$ and say $I\subseteq J.$ Then $I\cap J=I$ and $\overline{I}\subseteq
\overline{J}$ and so $\overline{I\cap J}=\overline{I}=\overline{I}\cap
\overline{J}.$

\item Assume that $S$ is bi-austere (resp. left austere, right austere). It
follows that $\mathfrak{K}(S)$ (resp. $\mathfrak{K}_{l}(S),$ $\mathfrak{K}%
_{r}(S)$) is either $\{S\}$ or $\{\{0\},S\},$ which are clearly closed under
addition. It follows by Theorem \ref{kurat-equiv} that $S$ is bi-Kuratowski
(resp. left Kuratowski, right Kuratowski).

\item Assume that $S$ is a bi-austere demiring. Let $I,J$ be ideals of $S$
and assume w.l.o.g. that $I\neq \{0\}\neq J.$ Then we have only two cases:

\textbf{Case I: }$S\ $is \emph{not} a hemiring. In this case, $\{0\}$ is not
an ideal of $S$ and $I\cap J\neq \{0\}.$ It follows that $S=\overline{I\cap J%
}\subseteq \overline{I}\cap \overline{J},$ whence $\overline{I\cap J}=S=%
\overline{I}\cap \overline{J}.$

\textbf{Case II:}$\ S$ is a hemiring but $I\cap J\neq \{0\}.$ As in Case I,
we have $\overline{I\cap J}=S=\overline{I}\cap \overline{J}.$

\textbf{Claim:}\ The case $S$ is a hemiring and $I\cap J=\{0\}$ is
impossible.

Let $s,t\in S.$ Since $\overline{I}=S=\overline{J},$ there exist $%
a,a^{\prime }\in I$ and $b,b^{\prime }\in J$ such that $s+a=a^{\prime }$ and
$t+b=b^{\prime }.$ So, we have $sb+ab=a^{\prime }b,\quad sb^{\prime
}+ab^{\prime }=a^{\prime }b^{\prime },\quad st+sb=sb^{\prime }$. Since $%
IJ\subseteq I\cap J=\{0\},$ it follows that $sb=0=sb^{\prime },$ whence $%
st=0.$ Thus every product in $S$ is $0$ and so the ideals of $S$ are
precisely the submonoids of the additive monoid $(S,+,0).$ However, $(S,+,0)$
is uniform by Lemma \ref{uniform-monoid}, a contradiction. We conclude that $%
S$ is bi-uniform and bi-nucleus.

\item Let $S$ be left\ austere (the proof of the corresponding result in
case $S$ is right austere is similar). We have two cases:

\textbf{Case I:}\ $\mathfrak{K}_{l}(S)=\{S\}.$ In this case, there are no
left ideals $I,J$ with $I\cap J=\{0\}:\ $Otherwise, $\{0\}$ is a subtractive
left ideal and $\mathfrak{K}_{l}(S)=\{\{0\},S\}.$

$(\Longrightarrow )\ $Assume that $S$ is left nucleus. It follows by
Proposition \ref{leftN-leftM} that $S$ is left-meet. Let $I,$ $J$ be any
left ideals of $S$ with $I\backslash \{0\}\neq \varnothing $ and $%
J\backslash \{0\}\neq \varnothing .$ Then $I\cap J\neq \emptyset .$
Moreover, $(I\cap J)\backslash \{0\}\neq \varnothing $ as shown above. So, $%
S $ is left uniform.

$(\Longleftarrow )$ Assume that $S$ is left-meet. Let $I$ and $J$ be left
ideals. Since $I\cap J\neq \{0\}$ and $I\cap J\neq \varnothing ,$ we
conclude that $S=\overline{I\cap J}\subseteq \overline{I}\cap \overline{J},$
whence $\overline{I\cap J}=S=\overline{I}\cap \overline{J}.$ We conclude
that $S$ is left nucleus.

\textbf{Case II:}\ $\mathfrak{K}_{l}(S)=\{\{0\},S\}.$ In this case, $S$ is a
right hemiring.

$(\Longrightarrow )$ Assume that $S$ is left nucleus. It follows by
Proposition \ref{leftN-leftM} that $S$ is left-meet. Suppose $S$ were \emph{%
not} left uniform. Then there would exist two \emph{non-zero} left ideals $%
I,J$ of $S$ such that $\overline{I\cap J}=\overline{\{0\}}=\{0\},$ while $%
\overline{I}\cap \overline{J}=S\cap S=S$ and so $\overline{I\cap J}\neq
\overline{I}\cap \overline{J},$ a contradiction to the assumption that $S$
is left nucleus.

$(\Longleftarrow )$ Assume that $S$ is left-meet and left-uniform. Suppose $%
S $ were \emph{not} left nucleus. So, there would exist two \emph{non-zero}
left ideals $I,J$ such that $\overline{I\cap J}\varsubsetneqq \overline{I}%
\cap \overline{J}.$ It follows that $I\cap J\neq \varnothing $ since $S$ is
left-meet, and that $(I\cap J)\backslash \{0\}\neq \varnothing $ since $S$
is left uniform. So, $\overline{I\cap J}=S,$ a contradiction. So, $\overline{%
I\cap J}=\overline{I}\cap \overline{J}$ for every pair $\{I,J\}$ of left
ideals of $S,$ i.e. $S$ is left nucleus.$\blacksquare $
\end{enumerate}
\end{Beweis}

\bigskip

While a $k$-bi-uniserial demiring is a bi-Kuratowski demiring, the following
example shows that the condition that the demiring $S$ is \emph{bi-uniserial}
in Proposition \ref{ex-bi-Kurat} (2)\ \emph{cannot} be weakened to $S$ is $k$%
-bi-uniserial even for commutative additively idempotent semirings.

\begin{ex}
\label{k-uniserial}Consider the chain
\begin{equation*}
C_{5}:\{0,a,b,c,1\},\text{ }0<a<b<c<1
\end{equation*}%
and the induced semiring $S_{\vee }(C_{5}).$ By Proposition \ref%
{semiring-join} (or as one can compute directly), we have%
\begin{eqnarray*}
\mathfrak{I}(S_{\vee }(C_{5})) &=&\{C_{5}\}\cup \{I\subset C_{5}\text{ }|%
\text{ }0\in I,\text{ }1\notin I,\text{ }I\text{ closed under }\max \}; \\
\mathfrak{K}(S_{\vee }(C_{5})) &=&\mathfrak{D}(C_{5})=\{\{0\},\{0,a\},%
\{0,a,b\},\{0,a,b,c\},C_{5}\}.
\end{eqnarray*}%
Notice that $\mathfrak{K}(S_{\vee }(C_{5}))$ is linearly ordered:%
\begin{equation*}
\{0\}\subset \{0,a\}\subset \{0,a,b\}\subset \{0,a,b,c\}\subset C_{5},
\end{equation*}%
whence $S_{\vee }(C_{5})$ is $k$-uniserial. Once can also easily check that $%
S_{\vee }(C_{5})$ is a Kuratowski semiring. Notice that $S_{\vee }(C_{5})$
is \emph{not} a subtractive semiring (the ideal $B:=\{0,b\}$ is \emph{not}
subtractive as $a+b=b\in B,$ so $a\in \overline{B}$ but $a\notin B$).

On the other hand, $S$ is \emph{not} a nucleus semiring. Consider the ideals
$I=\{0,a\}$ and $J=\{0,b\}.$ Then $\overline{I}=I$ and $\overline{J}%
:=\{0,a,b\}$ and so%
\begin{equation*}
\overline{I\cap J}=\overline{\{0\}}=\{0\}\neq \{0,a\}=\{0,a,\}\cap \{0,a,b\}=%
\overline{I}\cap \overline{J}.
\end{equation*}%
Notice that $I\parallel J,$ whence $S$ is \emph{not} bi-uniserial.$%
\blacksquare $
\end{ex}

\bigskip

The following example shows that the converse of Proposition \ref%
{ex-bi-Kurat} (4) is not true even for commutative \emph{rings}.

\begin{ex}
Consider the integral domain $\mathbb{Z}.$ Since $\mathbb{Z}$ is a ring, $%
\mathbb{Z}$ is subtractive whence bi-nucleus. Since $\mathbb{Z}$ is a
domain, $\mathbb{Z}$ is uniform. However, $\mathbb{Z}$ is \emph{not}
austere, e.g. $2\mathbb{Z}$ is a non-zero proper subtractive ideal of $%
\mathbb{Z}$.$\blacksquare $
\end{ex}

\bigskip

The following example shows that the one-sided version of Proposition \ref%
{ex-bi-Kurat} (4) does not hold even for semirings:

\begin{ex}
\label{1-sided-wrong}Consider the infinite chain%
\begin{equation*}
T=\{0,1\}\sqcup \{a_{n}:n\in \mathbb{W}\},\qquad
0<1<a_{0}<a_{1}<a_{2}<\cdots ,
\end{equation*}%
and%
\begin{equation*}
\psi :\mathbb{W}\longrightarrow \mathbb{W},\text{ }n\longmapsto 2\left\lceil
\frac{n}{2}\right\rceil =\left\{
\begin{tabular}{ccc}
$n,$ &  & $n$ is even \\
$n+1,$ &  & $n$ is odd%
\end{tabular}%
\right. .
\end{equation*}%
Define%
\begin{eqnarray*}
a_{m}\cdot _{\psi }a_{n} &=&a_{\psi (m)+n}\text{ for all }m,n\in \mathbb{W};
\\
0\cdot _{\psi }x &=&0=x\cdot _{\psi }0,\quad x\cdot _{\psi }1=x=1\cdot
_{\psi }x\quad \text{for all }x\in T.\quad
\end{eqnarray*}%
The addition in the \emph{subscript} is ordinary integer addition, not
semiring addition.

Notice that the map $\psi $ is idempotent (i.e. $\psi ^{2}=\psi $),
nondecreasing, $\psi (n)\geq n$ and that $\psi (2r+n)=2r+\psi (n).$ In
particular, $\psi (\psi (m)+n)=\psi (m)+\psi (n).$ Consequently
multiplication is associative and nondecreasing in both variables. A
nondecreasing map on a chain preserves binary maxima and so: if $x\leq y$,
then $\psi (\max \{x,y\})=\psi (y)=\max \{\psi (x),\psi (y)\}.$ Applying
this proves both distributive laws. Hence $T_{\max }^{\cdot _{\psi
}}:=(T;\max ,0;\cdot _{\psi },1)$ is a semiring, which is \emph{%
noncommutative} since%
\begin{equation*}
a_{1}\cdot _{\psi }a_{0}=a_{2}\neq a_{1}=a_{0}\cdot _{\psi }a_{1}.
\end{equation*}%
To determine all its ideals, set for $p,q\in \mathbb{W}:$%
\begin{equation*}
E_{p}=\{a_{2r}\text{ }\mid \text{ }r\geq p\},\text{ }O_{q}=\{a_{2r+1}\text{ }%
\mid \text{ }r\geq q\},\text{ }E_{\infty }=O_{\infty }=\varnothing .
\end{equation*}%
Then%
\begin{equation*}
\mathfrak{I}_{l}(T_{\max }^{\cdot _{\psi }})=\left\{ \{0\}\cup E_{p}\cup
O_{q}\text{ }\mid \text{ }p,q\in \mathbb{W}\cup \{\infty \}\right\} \cup
\{T\}.
\end{equation*}%
Setting $T_{n}=\{0\}\cup \{a_{m}$ $\mid $ $m\geq n\},$ we obtain
\begin{equation*}
\mathfrak{I}_{r}(T_{\max }^{\cdot _{\psi }})=\mathfrak{I}(T_{\max }^{\cdot
_{\psi }})=\{\{0\},T\}\cup \{T_{n}\text{ }\mid \text{ }n\in \mathbb{W}\}.
\end{equation*}%
Each $T_{n}$ is stable on both sides because $\psi (m)+r\geq r$ and $\psi
(r)+m\geq r$.

In any additively idempotent structure with addition the join, we have for
any ideal $I:$%
\begin{equation*}
\overline{I}=\{x\text{ }\mid \text{ }x\leq i\text{ for some }i\in I\}.
\end{equation*}%
Every nonzero left ideal of the present semiring contains an unbounded
parity tail. Every nonzero right ideal contains an unbounded full tail.
Therefore, $\overline{I}=T$ for every nonzero left (right) ideal of $T_{\max
}^{\cdot _{\psi }},$ i.e.%
\begin{equation*}
\mathcal{K}_{l}(T_{\max }^{\cdot _{\psi }})=\mathcal{K}_{r}(T_{\max }^{\cdot
_{\psi }})=\mathcal{K}(T_{\max }^{\cdot _{\psi }})=\{\{0\},T\}.
\end{equation*}%
Thus $T_{\max }^{\cdot _{\psi }}$ is an austere semiring. Nevertheless, the
left ideals $I=\{0\}\cup E_{0}$ and $J=\{0\}\cup O_{0}$ satisfy
\begin{equation*}
I\cap J=\{0\},\qquad \overline{I\cap J}=\{0\}\neq T=\overline{I}\cap
\overline{J},
\end{equation*}%
whence $T_{\max }^{\cdot _{\psi }}$ is \emph{neither} left nucleus \emph{nor}
left uniform. Notice that all left ideals of $T_{\max }^{\cdot _{\psi }}$
contain $0,$ so $T_{\max }^{\cdot _{\psi }}$ is already completely left-meet.

On the other hand, $\mathfrak{I}(T_{\max }^{\cdot _{\psi }})=\mathfrak{I}%
_{r}(T_{\max }^{\cdot _{\psi }})$ are chains and so $T_{\max }^{\cdot _{\psi
}}$ is bi-nucleus and right nucleus. Moreover, $T_{\max }^{\cdot _{\psi }}$
is a Kuratowski semiring.$\blacksquare $
\end{ex}

The following example shows that a left austere demiring can be neither
left-meet nor left nucleus.

\begin{ex}
\label{la-Not-lM}Consider the set $\mathbb{W}$ of whole numbers with the
usual ordering and define%
\begin{equation}
\phi :\mathbb{W}\longrightarrow \mathbb{W},\quad n\longmapsto 2\left\lfloor
\frac{n}{2}\right\rfloor =\left\{
\begin{tabular}{ccc}
$n,$ &  & $n$ is even \\
$n-1,$ &  & $n$ is odd%
\end{tabular}%
\right. .
\end{equation}%
Notice that $\phi $ is nondecreasing, whence it preserves maxima and $\phi $
is idempotent (i.e. $\phi ^{2}=\phi $). Moreover, $\phi (m)$ is even for
every $m\in \mathbb{W},$ whence $\phi (\phi (m)+n)=\phi (m)+\phi (n)$ for
every $n\in \mathbb{W}.$ It follows that $\mathbb{W}_{\max }^{\times _{\phi
}}=(\mathbb{W};\max ,0;\times _{\phi })$ is a pre-hemiring where%
\begin{equation}
m\times _{\phi }n:=\phi (m)+n\text{ for all }m,n\in \mathbb{W}
\label{mal_pho}
\end{equation}%
and is noncommutative as $1\times _{\phi }0=0\neq 1=0\times _{\phi }1.$
Moreover, $\mathbb{W}_{\max }^{\times _{\phi }}$ is \emph{neither} a left
hemiring \emph{nor} a right hemiring as $0\times _{\phi }1=1$ and $2\times
_{\phi }0=2.$

Let $I$ be a left ideal and choose $i\in I$. For every $k\geq 0$, we have $%
(2k)\times _{\phi }i=2k+i\in I.$ Thus $I$ is unbounded. Given $s\in S$,
choose $k$ with $2k+i\geq s$. Both $2k+i$ and $\max (s,(2k+i))=2k+i$ belong
to $I$, whence $s\in \overline{I}$. It follows that $\overline{I}=S$ for
every left ideal $I$. In particular the only subtractive left ideal is $S$.

Now set
\begin{equation*}
E:=\{2k\text{ }\mid \text{ }k\geq 0\},\qquad O:=\{2k+1\text{ }\mid \text{ }%
k\geq 0\}.
\end{equation*}%
Each set is closed under maximum. For $s\in \mathbb{W}_{\max }^{\times
_{\phi }}$, left multiplication $s\times _{\phi }n=\phi (s)+n$ preserves the
parity of $n,$ whence both sets are left ideals. But%
\begin{equation*}
E\cap O=\varnothing ,\quad \overline{E}=\mathbb{W}=\overline{O},\quad
\overline{E\cap O}=\varnothing \neq S=\overline{E}\cap \overline{O}.
\end{equation*}%
Since $\mathfrak{K}_{l}(S)=\{\mathbb{W}\},$ the demiring $\mathbb{W}_{\max
}^{\times _{\phi }}$ is left austere. Yet, $S$ is \emph{neither} left
nucleus, \emph{nor} left-meet.$\blacksquare ${\normalsize \hfill }
\end{ex}

The following example shows that the left-meet condition cannot be dropped
from the assumptions of Proposition \ref{ex-bi-Kurat} (5):

\begin{ex}
\label{not-LM}Consider the two-element chain $C_{2}:0<1$ and the associated
\emph{pre-hemiring }$C_{2}^{\cdot _{r}}=(C_{2},\max ,\cdot _{r}).$ Then%
\begin{equation*}
\begin{tabular}{lllllll}
$\mathfrak{I}_{l}(C_{2}^{\cdot _{r}})$ & $=$ & $\{\{0\},\{1\},\{0,1\}\},$ &
& $\mathfrak{K}_{l}(C_{2}^{\cdot _{r}})$ & $=$ & $\{\{0\},\{0,1\}\},$ \\
$\mathfrak{I}_{r}(C_{2}^{\cdot _{r}})$ & $=$ & $\{\{0,1\}\},$ &  & $%
\mathfrak{K}_{r}(C_{2}^{\cdot _{r}})$ & $=$ & $\{\{0,1\}\},$ \\
$\mathfrak{I}(C_{2}^{\cdot _{r}})$ & $=$ & $\{\{0,1\}\},$ &  & $\mathfrak{K}%
(C_{2}^{\cdot _{r}})$ & $=$ & $\{\{0,1\}\}.$%
\end{tabular}%
\end{equation*}%
Notice that the right hemiring $C_{2}^{\cdot _{r}}$ is a left austere
demiring. Although $C_{2}^{\cdot _{r}}$ is left uniform, $C_{2}^{\cdot _{r}}$
is \emph{not} left nucleus as%
\begin{equation*}
\overline{\{0\}\cap \{1\}}=\overline{\varnothing }=\varnothing
\varsubsetneqq \{0\}=\{0\}\cap \{0,1\}=\overline{\{0\}}\cap \overline{\{1}\}.
\end{equation*}%
The defect results from $C_{2}^{\cdot _{r}}$ failing to be left-meet as $%
\{0\}\cap \{1\}=\varnothing .$ On the other hand, $S$ is clearly right
austere, right-uniform and right-meet, whence right-nucleus ($\{0,1\}$ is
the only right ideal of $C_{2}^{\cdot _{r}}$).$\blacksquare $
\end{ex}

\bigskip

\begin{lem}
\label{key-C-subt}Let $(S,+,\cdot )$ be a demiring. Let $A,B,C\subseteq S$
be \emph{nonempty} subsets. If $A\subseteq C,$ and $C\subseteq S$ is
subtractive and closed under addition and $B\cap C\neq \varnothing ,$ then%
\begin{equation}
(A+_{\text{Set}}B)\cap C=A+_{\text{Set}}(B\cap C).  \label{key-subt}
\end{equation}
\end{lem}

\begin{Beweis}
Since $C$ is closed under addition, we have $A+_{\text{Set}}(B\cap
C)\subseteq (A+_{\text{Set}}B)\cap C$ is clear. Conversely, let $x\in (A+_{%
\text{Set}}B)\cap C$ and write $x=a+b$ with $a\in A$ and $b\in B$. Since $%
A\subseteq C$, both $a$ and $x=a+b$ belong to $C$. The subtractivity of $C$
then implies $b\in C$. Thus $b\in B\cap C$ and $x\in A+_{\text{Set}}(B\cap
C).\blacksquare $
\end{Beweis}

\begin{lem}
\label{key-C-ideals}Let $(S,+,\cdot )$ be a demiring.

\begin{enumerate}
\item Let $I,J,K\subseteq S$ be two-sided ideal of $S$ and assume that $%
K\subseteq S$ is subtractive. If $I\subseteq K,$ then%
\begin{equation}
(I+J)\cap K=I+(J\cap K).  \label{key-ideal-mod}
\end{equation}%
In particular, if $I\subseteq K\subseteq I+J,$ then%
\begin{equation}
K=I+(J\cap K).  \label{K=I+JK}
\end{equation}

\item Let $I,J,K\subseteq S$ be left (right) ideals of $S$ with $I\subseteq
K.$

\begin{enumerate}
\item Assume that $K\subseteq S$ is subtractive and $S$ is left-meet (right
meet) demiring. Then $(I+J)\cap K=I+(J\cap K).$ In particular, if $%
I\subseteq K\subseteq I+J,$ then $K=I+(J\cap K).$

\item Assume that $J,K\subseteq S$ are subtractive and $S$ is $k$-left-meet (%
$k$-right meet) demiring. Then $(I+J)\cap K=I+(J\cap K).$ In particular, if $%
I\subseteq K\subseteq I+J,$ then $K=I+(J\cap K).$
\end{enumerate}
\end{enumerate}
\end{lem}

\begin{Beweis}
We prove only (1)\ as the proof of (2) is similar (noting that the
additional assumptions on $S$ are only to guarantee that $J\cap K\neq
\varnothing $). Let $I,$ $J,$ $K$ be ideals of $S$ and assume that $K$ is
subtractive. If $I\subseteq K,$ then we have%
\begin{equation*}
\begin{tabular}{lllll}
$(I+J)\cap K$ & $=$ & $(I\cup J\cup (I+_{\text{Set}}J))\cap K$ &  &  \\
& $=$ & $I\cup (J\cap K)\cup ((I+_{\text{Set}}J))\cap K)$ &  &  \\
& $=$ & $I\cup (J\cap K)\cup (I+_{\text{Set}}(J\cap K))$ &  & (by \ref%
{key-subt}) \\
& $=$ & $I+(J\cap K)$ &  &
\end{tabular}%
\end{equation*}%
If $I\subseteq K\subseteq I+J,$ then we have $K=(I+J)\cap K=I+(J\cap K)$ by
(1).$\blacksquare $
\end{Beweis}

\begin{theorem}
\label{kurat-k-modular}Let $(S,+,\cdot )$ be a demiring.

\begin{enumerate}
\item If $S$ is bi-Kuratowski, then $S$ is $k$-bi-modular.

\item If $S$ is a left Kuratowski (right Kuratowski)\ $k$-left-meet ($k$%
-right-meet) demiring, then $S$ is left $k$-modular (right $k$-modular).
\end{enumerate}
\end{theorem}

\begin{Beweis}
\begin{enumerate}
\item Assume that $S$ is a bi-Kuratowski demiring. Then $\mathfrak{K}(S)$ is
closed under addition by Theorem \ref{kurat-equiv}. For any subtractive
ideals $I,$ $J\in \mathfrak{K}(S),$ we have $I\vee _{k}J=\overline{I+J}=I+J.$
It follows by Lemma \ref{key-C-ideals} that $S$ is $k$-bi-modular.

\item Similar to (1). Notice that the assumptions that $S$ is a $k$%
-left-meet ($k$-right-meet)$\ $demiring is to guarantee that $\mathfrak{K}%
_{l}(S)$ ($\mathfrak{K}_{r}(S)$) is closed under intersections (cf. Lemma %
\ref{key-C-ideals} (2-b)).$\blacksquare $
\end{enumerate}
\end{Beweis}

\bigskip

The assumption that $S$ is a Kuratowski demiring in Theorem~\ref%
{kurat-k-modular} is a sufficient condition for the modularity of $\mathfrak{%
K}(S)$ but \emph{not} a necessary as Example~\ref{N0-k-lat} shows.

\bigskip

\begin{ex}
\label{N0-k-lat}The commutative semiring $\mathbb{W}_{+}^{\times }=(\mathbb{W%
};+,0;\times ,1)$ of whole numbers is $k$-modular but \emph{neither} modular
\emph{nor} a Kuratowski semiring.

\textbf{Step I:} $\mathfrak{K}(\mathbb{W}_{+}^{\times })=\{n\mathbb{W}$ $|$ $%
n\geq 0\}.$

Let $I$ be a nonzero subtractive ideal of $\mathbb{W}$ and let $n$ be its
least positive element. Because $I$ is an ideal, $n\mathbb{W}\subseteq I$.
If $m\in I$, write $m=qn+r$ with $0\leq r<n$. Then $qn\in I$ and $qn+r=m\in
I $, so subtractivity gives $r\in I$. By minimality of $n$, $r=0$. Hence $I=n%
\mathbb{W}$. Conversely, each $n\mathbb{W}$ is subtractive: if $x=nq$ and $%
x+y=np$ with $x,y,p\in \mathbb{W}$, then $p\geq q$ and $y=n(p-q)$.

\textbf{Step II:}\ For $m,n\geq 1$, the lattice operations in $\mathfrak{K}(%
\mathbb{W}_{+}^{\times })$ are
\begin{equation*}
m\mathbb{W}\wedge n\mathbb{W}=\func{lcm}(m,n)\mathbb{W}\text{ and }m\mathbb{W%
}\overline{\vee }n\mathbb{W}=\overline{m\mathbb{W}+n\mathbb{W}}=\gcd (m,n)%
\mathbb{W}.\qquad
\end{equation*}

\textbf{Step III:}\ The lattice of positive integers under divisibility is
distributive. This is because under prime factorization its meet and join
are coordinatewise minimum and maximum of prime exponents. Reversing the
order preserves distributivity, and adjoining the zero ideal as a new bottom
element also preserves distributivity. Therefore $\mathfrak{K}(\mathbb{W}%
_{+}^{\times })$ is distributive, whence modular.

\textbf{Step IV:} $\mathfrak{I}(\mathbb{W}_{+}^{\times })$ is \emph{%
nonmodular}. As shown in \cite[Example~6.36]{Gol1999}, $\mathfrak{I}(\mathbb{%
W}_{+}^{\times })$ contains a sublattice isomorphic to the pentagon $N_{5},$
whence nonmodular by Lemma \ref{mod-dist} (1). We can see this directly:
Take $A=2\mathbb{W}$, $B=3\mathbb{W}$ and $C=<2,5>=\mathbb{W}\backslash
\{1,3\}.$ Notice that $A\subseteq C$ and $B\cap C=3\mathbb{W}\backslash
\{3\}.$ Then%
\begin{equation*}
A+(B\cap C)=\mathbb{W}\backslash \{1,3,5,7\}\neq C=(A+B)\cap C.
\end{equation*}

\textbf{Step V:} $\mathfrak{K}(\mathbb{W}_{+}^{\times })$ is \emph{not}
closed under addition.

As we have seen in Step I, $2\mathbb{W}$ and $3\mathbb{W}$ are subtractive
ideals of $S.$ However, we have
\begin{equation*}
I:=2\mathbb{W}+3\mathbb{W}=\{0,2,3,4,5,\cdots \}
\end{equation*}%
is \emph{not} subtractive: indeed, $2,$ $2+1=3\in I$ but $1\notin I.$ On the
other hand, notice that
\begin{equation*}
2\mathbb{W}\overline{\vee }3\mathbb{W}=\overline{2\mathbb{W}+3\mathbb{W}}=%
\overline{\{0,2,3,4,5,\cdots \}}=\mathbb{W},
\end{equation*}%
so $\mathbb{W}$ is \emph{not} a Kuratowski semiring by Theorem \ref%
{kurat-equiv}.$\blacksquare $
\end{ex}

The following example illustrates that the expected left-meet assumption in %
\ref{kurat-k-modular} could be weakened to $k$-left-meet, and that this
weakening is strict, even for a finite right-hemiring. Moreover, it provides
an example of a bi-modular demiring which is right modular but \emph{not}
left modular, although its lattice of subtractive left ideals is \emph{%
distributive}.

\begin{ex}
Consider the five-element lattice $B_{2}^{\sharp }=\{0,a,b,t,1^{\sharp
}\}=B_{2}\sqcup \{1^{\sharp }\},$ where%
\begin{equation*}
0\prec a,\ b\prec t\prec 1^{\sharp },\qquad a\parallel b.
\end{equation*}%
Define
\begin{equation*}
x+y:=x\vee y,\qquad x\cdot _{r}y:=y\quad \text{for all }x,y\in B_{2}^{\sharp
}.
\end{equation*}%
Then $S=(B_{2}^{\sharp }{};\vee ,0;\cdot _{r})$ is a right-hemiring that is
not a left hemiring. It's obvious that%
\begin{equation*}
\mathfrak{I}_{l}(S)=\{I\subseteq S\text{ }\mid \text{ }I\neq \varnothing
\text{ and }I\text{ is closed under }\vee \}\text{ and }\mathfrak{I}%
_{r}(S)=\{S\}.
\end{equation*}%
Moreover, one can see easily that a left ideal $I$ of $S$ is subtractive if
and only if $I$ is a down-set, whence%
\begin{equation*}
\mathfrak{K}_{l}(S)=\{(\downarrow x]\text{ }\mid \text{ }x\in B_{2}^{\sharp
}\}=\{\{0\},\{0,a\},\{0,b\},B_{2},B_{2}^{\sharp }\}\text{ and }\mathfrak{K}%
_{r}(S)=\{S\}.
\end{equation*}%
Notice that $\mathfrak{K}_{l}(S)\cong B_{2}^{\sharp }.$ Clearly, $S$ is
(completely $k$-left-meet). However, $S$ is not left-meet as $\{a\},\{b\}\in
\mathfrak{I}_{l}(S)$ but $\{a\}\cap \{b\}=\varnothing .$

\textbf{Claim I: }$S$ is a left-Kuratowski demiring, whence left $k$-modular.

\begin{Beweis}
For any $x,y\in B_{2}^{\sharp },$ we have $(\downarrow x]\cap (\downarrow
y]=(\downarrow (x\wedge y)]$ and
\begin{equation*}
(\downarrow x]+(\downarrow y]=(\downarrow x]+(\downarrow y]\cup \{u\vee v%
\text{ }\mid \text{ }u\leq x,\ v\leq y\}\overset{B_{2}^{\sharp }\text{ is
distributive}}{=}(\downarrow (x\vee y)].
\end{equation*}%
So, $\mathfrak{K}_{l}(S)$ is closed under addition, whence $S$ is a left
Kuratowski demiring by Theorem \ref{kurat-equiv}. Moreover,
\begin{equation*}
(\mathfrak{K}_{l}(S),\cap ,\vee _{k})\cong (B_{2}^{\sharp },\wedge ,\vee ).
\end{equation*}%
Since $B_{2}^{\sharp }$ is distributive, we conclude that $S$ is left $k$%
-distributive, whence left $k$-modular.

\textbf{Claim II:}\ $S$ is \emph{not} left-modular.

Consider the left ideals
\begin{equation*}
A:=\{a\},\qquad B:=\{b\},\qquad C:=\{a\}.
\end{equation*}%
Then we have $A+_{\mathrm{Set}}B=\{t\},$ whence $A+B=\{a,b,t\}.$ Notice that
$A\subseteq C\subseteq A+B.$ If $\mathfrak{I}_{l}(S)$ were modular, there
would exist a left ideal $D\subseteq B$ such that $C=A+D.$ However, $B=\{b\}$
is a singleton and $D$ must be nonempty and $D=B$ does not work as%
\begin{equation*}
A+D=A+B=\{a,b,t\}\neq \{a\}=C.
\end{equation*}

On the other hand, $S$ is trivially bi-modular and right modular since $%
\mathfrak{I}(S)=\mathfrak{I}_{r}(S)=\{S\}.\blacksquare $
\end{Beweis}
\end{ex}

The following result recovers \cite[Proposition 6.38]{Gol1999} and extends
it to demirings.

\begin{cor}
\label{subt-modular}Let $(S,+,\cdot )$ be a demiring.

\begin{enumerate}
\item If $S$ is a bi-subtractive demiring, then $S$ is bi-modular demiring.

\item If $S$ is left-subtractive (right-subtractive)\ demiring, then $S$ is
a left modular (right modular) demiring.
\end{enumerate}
\end{cor}

\begin{Beweis}
Every bi-subtractive (resp. left subtractive, right subtractive) demiring is
bi-Kuratowski (resp. left Kuratowski, right Kuratowski), whence $\mathfrak{K}%
(S)=\mathfrak{I}(S)$ (resp. $\mathfrak{K}_{l}(S)=\mathfrak{I}_{l}(S),$ resp.
$\mathfrak{K}_{r}(S)=I_{r}(S)$) is modular.$\blacksquare $
\end{Beweis}

\begin{thm}
\label{nucleus-K-modular}If $S$ is a bi-nucleus (resp. left nucleus, right
nucleus, nucleus) demiring, then $S$ is $k$-bi-modular (resp. left $k$%
-modular, right $k$-modular, $k$-modular).
\end{thm}

\begin{Beweis}
Let $A,B,C\in \mathfrak{K}(S)$ with $A\subseteq C$. First of all notice that%
\begin{equation}
(A+B)\cap C=A+(B\cap C).  \label{ord-modular}
\end{equation}%
The inclusion $A+(B\cap C)\subseteq (A+B)\cap C$ is clear. Conversely, let $%
x\in (A+B)\cap C.$

If $x\in A\cap C$ ($x\in B\cap C$), then $x\in A+(B\cap C).$

If $x=a+b\in C$ with $a\in A$ and $b\in B$, then the subtractivity of $C$
implies $b\in C$ and so $b\in B\cap C,$ i.e. $x=a+b\in A+(B\cap C).$

It follows that%
\begin{equation*}
\begin{tabular}{ccccc}
$(A\vee _{k}B)\wedge _{k}C$ & $=$ & $\overline{A+B}\cap C$ & $=$ & $%
\overline{A+B}\cap \overline{C}$ \\
& $\overset{S\text{ is bi-nucleus}}{=}$ & $\overline{(A+B)\cap C}$ & $%
\overset{\text{(\ref{ord-modular})}}{=}$ & $\overline{A+(B\cap C)}$ \\
& $=$ & $A\vee _{k}(B\cap C)$ & $=$ & $A\vee _{k}(B\wedge _{k}C).$%
\end{tabular}%
\end{equation*}%
Therefore $\mathfrak{K}(S)$ is modular.$\blacksquare $
\end{Beweis}

\bigskip

\begin{thm}
\label{S(L)-K-N}\emph{(\cite[Corollary 3.3 (3), Theorem 3.11]{Abu2026}) }Let
$(L,\vee ,0)$ be a bounded join-semilattice with a join-irreducible top $%
1\neq 0.$

\begin{enumerate}
\item $S_{\vee }(L)$ is a Kuratowski semiring if and only if $L$ a is
distributive join-semilattice.

\item $S_{\vee }(L)$ is a nucleus semiring if and only if $\left\vert
L\right\vert =2$ or $\left\vert L\right\vert =3.$
\end{enumerate}
\end{thm}

Bi-Kuratowski demirings are $k$-bi-modular (\ref{kurat-k-modular}) and
bi-nucleus demirings are $k$-bi-modular (Theorem \ref{nucleus-K-modular}).
The following example shows that the converse of both statements is \emph{not%
}. In fact, it provides a $k$-modular semiring that is \emph{neither}
Kuratowski \emph{nor} nucleus. This can be considered as an additional
counterexample to \cite{GD2024} (and \cite{Gos2023}) which claimed that
every (commutative) semiring is \emph{completely nucleus}! Other
counterexamples were provided in \cite[Remark 2.6]{SGBS} and \cite[Theorems
3.6 $\&$ A.6]{Nas}. One more example (of a different nature) is Example \ref%
{N5+1}.

\begin{ex}
\label{noK-noN}Consider the diamond%
\begin{equation*}
M_{3}:e\prec a,b,c\prec t,\qquad a\parallel b\parallel c.
\end{equation*}%
Since $t$ is \emph{not} join-irreducible, we need to adjoin $1^{\sharp }$ on
the top of $M_{3}.$
\begin{figure}[tbph]
\centering
\begin{minipage}[t]{0.46\textwidth}
\centering
\textbf{The lattice $M_3$}\par\medskip
\begin{tikzpicture}[scale=0.9, every node/.style={draw,circle,inner sep=1.5pt,minimum size=6mm}]
\node (top) at (0,2.0) {$t$};
\node (a) at (-1.05,1.0) {$a$};
\node (b) at (0,1.0) {$b$};
\node (c) at (1.05,1.0) {$c$};
\node (bot) at (0,0) {$0$};
\draw (bot)--(a) (bot)--(b) (bot)--(c);
\draw (a)--(top) (b)--(top) (c)--(top);
\end{tikzpicture}
\end{minipage}\hfill
\begin{minipage}[t]{0.46\textwidth}
\centering
\textbf{The lattice} $M_3 ^{\sharp}:=M_{3}\sqcup \{1^{\sharp }\}$.\par\medskip
\begin{tikzpicture}[scale=0.9, every node/.style={draw,circle,inner sep=1.5pt,minimum size=6mm}]
\node (one) at (0,3.0) {$1^{\sharp}$};
\node (top) at (0,2.0) {$t$};
\node (a) at (-1.05,1.0) {$a$};
\node (b) at (0,1.0) {$b$};
\node (c) at (1.05,1.0) {$c$};
\node (bot) at (0,0) {$0$};
\draw (one)--(top);
\draw (top)--(a) (top)--(b) (top)--(c);
\draw (a)--(bot) (b)--(bot) (c)--(bot);
\end{tikzpicture}
\end{minipage}
\caption{The lattices $M_{3}$ and $M_{3}^{\sharp }$}
\end{figure}
Consider the associated additively idempotent semiring $S_{\vee
}(M_{3}^{\sharp })=(M_{3}^{\sharp };+,0;\cdot _{\vee },1^{\sharp })\ $with $%
0=e.$ By Lemma \ref{mod-dist}, $M_{3}$ whence $M_{3}^{^{\sharp }}$ are
modular but \emph{not} distributive. It follows by Proposition \ref%
{semiring-join} (3) that $S_{\vee }(M_{3}^{\sharp })$ is a $k$-modular
semiring.

By Lemma \ref{mod-dist}, $M_{3}^{\sharp }$ is \emph{not} distributive whence
it follows by Theorem \ref{S(L)-K-N} that $S_{\vee }(M_{3}^{\sharp })$ is
\emph{not} a Kuratowski semiring. On the other hand, $S_{\vee
}(M_{3}^{\sharp })$ is \emph{not} nucleus since $\left\vert M_{3}^{\sharp
}\right\vert =6>3.$We can also double check this by hand. Consider the ideals%
\begin{equation*}
A=\{0,a\},\text{ }B=\{0,b\},\text{ }I=\{0,a,b,t\},\text{ }J=\{0,c\}.
\end{equation*}%
Direct calculations show that%
\begin{equation*}
\overline{A}=A,\text{ }\overline{B}=B,\text{ }\overline{I}=\{0,a,b,c,t\},%
\text{ }\overline{J}=J.
\end{equation*}%
So, we have%
\begin{equation*}
\overline{A}+\overline{B}=A+B=I\varsubsetneqq \overline{I}=\overline{A+B}%
\text{ and }\overline{I\cap J}=\overline{\{0\}}=\{0\}\varsubsetneqq J=%
\overline{J}=\overline{I}\cap \overline{J},
\end{equation*}%
i.e. $S_{\vee }(M_{3}^{\sharp })$ is \emph{neither} Kuratowski \emph{nor}
nucleus.$\blacksquare $
\end{ex}

\bigskip

\textbf{Declarations}

\bigskip

\begin{itemize}
\item \textbf{Funding: }No funding was received to assist with the
preparation of this manuscript.

\item \textbf{Financial Interests: }The author has no relevant financial or
non-financial interests to disclose.

\item \textbf{Usage of AI: }The manuscript was audited by ChatGPT 6.2 Astra
and Claude Sonnet 5.5. The author is solely responsible for the correctness
of all results and examples/counterexamples in this manuscript.
\end{itemize}

\end{document}